\documentclass[3p,times]{elsarticle}
\usepackage{amsmath,amssymb,amsfonts,amsthm}
\usepackage{bm}
\usepackage{graphicx}
\usepackage{tabularx}
\usepackage{capt-of}
\usepackage{placeins}
\usepackage{algorithm}
\usepackage{algpseudocode}
\usepackage{amsthm}
\theoremstyle{definition}
\newtheorem{example}{Example}[section]

\usepackage[colorlinks,linkcolor=blue,citecolor=blue]{hyperref}

\theoremstyle{definition}

\theoremstyle{plain}

\newcommand{\seedstat}[2]{\shortstack{$#1$\\[-1pt]{\scriptsize$(#2)$}}}
\numberwithin{equation}{section}
\begin{document}
% Preserve the first-author ordering of the curated bibliography.
\nocite{*}

\begin{frontmatter}

\title{An ELM-Based Wave-Family-Aware Neural Method with Topology Reconstruction for Hyperbolic Conservation Laws\footnote{This work was supported by NSFC (Grant no. 12571390).}}
\cortext[mycorrespondingauthor]{Corresponding author}
    \author[sjtu]{Jie Qu}
    \ead{coim\_pul@sjtu.edu.cn}
	\author[sjtu]{Jianguo Huang\corref{mycorrespondingauthor}}
	\ead{jghuang@sjtu.edu.cn}
	\address[sjtu]{School of Mathematical Sciences, and MOE-LSC,
		Shanghai Jiao Tong University, Shanghai 200240, China}

\begin{abstract}
We propose an event-driven, wave-family-aware neural method for hyperbolic conservation laws that adapts the interface–region decomposition to evolving wave configurations. The solution is represented by regional networks separated by learned moving interfaces, with different constructions for shocks, contact discontinuities, rarefaction fans, and compound waves. In particular, rarefaction regions employ endpoint-matched neural approximations, while compound waves are represented by coupling a shock interface with a characteristic boundary. To handle wave formation and interactions, an event-driven algorithm detects wave events and reconstructs the associated interface–region topology. Collisions between discontinuities are resolved through local Riemann problems, whereas events involving continuous characteristic fronts are treated using prescribed continuation rules. The resulting neural approximations are computed using extreme learning machines and damped Gauss--Newton optimization. Numerical experiments on one- and two-dimensional scalar conservation laws, shallow-water and Euler systems, and a coplanar magnetohydrodynamic shock tube demonstrate improved accuracy over the tested neural baselines and competitive performance with WENO5-Z on selected benchmarks.
\end{abstract}


\end{frontmatter}
\section{Introduction}

Hyperbolic systems of conservation laws arise in various physical models, including compressible gas dynamics, shallow-water flows, traffic flow, and multiphase transport. Their solutions may develop shocks, contact discontinuities, rarefaction fans, and compound waves, even from simple initial data. Shocks and contacts are represented by moving discontinuities satisfying the Rankine--Hugoniot conditions, with shocks additionally subject to entropy admissibility conditions, whereas rarefaction fans are bounded by characteristic curves \cite{Dafermos2016}. Compound waves consist of a shock attached to a rarefaction fan, as exemplified by a coplanar solution branch of the Brio--Wu magnetohydrodynamic Riemann problem, where an intermediate shock is attached to a slow rarefaction \cite{BrioWu1988,TakahashiYamada2013}.

The coexistence and interaction of these wave structures pose significant challenges for numerical approximation and have motivated the development of various numerical methods. Godunov introduced a conservative scheme based on local Riemann problems and cell-average updates, laying the foundation for modern finite-volume methods \cite{Godunov1959}. Essentially Non-Oscillatory (ENO) schemes achieve high-order accuracy through adaptive stencil selection \cite{HartenEngquistOsherChakravarthy1987}, while Weighted ENO (WENO) schemes further improve this approach using nonlinear smoothness-dependent weights \cite{Liu1994,JiangShu1996,Shu2020ENO}. Discontinuous Galerkin (DG) methods provide another class of high-order schemes based on piecewise-polynomial approximations and numerical fluxes \cite{Cockburn1989DG,CockburnShu1998DG}. Xu and Shu review the local DG extension for time-dependent PDEs with higher-order spatial derivatives \cite{XuShu2010LDG}. In contrast to the aforementioned shock-capturing methods, which resolve discontinuities over computational cells, front-tracking methods explicitly represent moving wave fronts and update their configurations following wave interactions \cite{HoldenRisebro2015}.

Neural-network-based methods provide a complementary approach to solving hyperbolic conservation laws. Physics-informed neural networks (PINNs) approximate solutions by minimizing residuals of the governing equations \cite{Raissi2019}. However, standard PINNs typically employ globally smooth approximations and pointwise strong-form residuals, making it difficult to accurately resolve discontinuities, where the Rankine--Hugoniot conditions must be satisfied \cite{LeVeque2002,DeRyck2024}. Several approaches have been developed to address these challenges. Conservative PINNs couple subdomain networks through conservation-based interface conditions \cite{Jagtap2020}. Extended PINNs (XPINNs) generalize the subdomain framework to space--time decompositions \cite{JagtapKarniadakis2020}. Weak PINNs (wPINNs) employ weak residuals and incorporate entropy information, with subsequent extensions improving dual-norm evaluation and boundary treatment for hyperbolic systems \cite{DeRyck2024,ChaumetGiesselmann2024}. For compressible flows, adaptive artificial viscosity, weighted losses, hard constraints, and uncertainty-based loss balancing have also been investigated \cite{Wassing2024,GhoreishiNaderan2026,ZhaoTaoLiu2026}. Urb\'an and Pons further incorporate local Riemann information into PINNs through modified flux Jacobians \cite{UrbanPons2025}. Alternatively, discontinuity geometry can be incorporated directly into neural representations. Lorin and Novruzi approximate piecewise-smooth solutions separated by learned discontinuity interfaces, enforce the Rankine--Hugoniot conditions, and address shock formation and interactions \cite{LorinNovruzi2024}. Sun et al. introduce a lift-and-embed method to represent discontinuous scalar solutions in a higher-dimensional space \cite{SunLiuJuXu2026}.

In addition to handling discontinuities, computational efficiency is another important consideration for neural PDE solvers. Extreme learning machines (ELMs) employ shallow neural networks with randomly initialized and fixed hidden-layer parameters, so that only the output coefficients need to be determined, typically through least-squares optimization \cite{HuangZhuSiew2006,HuangWangLan2011,HuangHuangSongYou2015}. Based on this idea, various fixed-feature neural methods have been developed for solving PDEs, including local ELM and domain-decomposition methods \cite{DongLi2021,LeeLeeRyoo2025}, random feature methods \cite{ChenChiEYang2022,ChiChenYang2024}, transferable neural networks (TransNet) \cite{ZhangBaoJuZhang2024,LuJuZhu2025}, and other methods \cite{HuangWu2025,SunWang2025}. For hyperbolic conservation laws, however, wave interactions can change not only the positions of interfaces but also the number, types, and connectivity of the regions they separate, requiring neural representations to adapt to evolving wave configurations.

\begin{figure}[t]
  \centering
  \includegraphics[width=\textwidth]{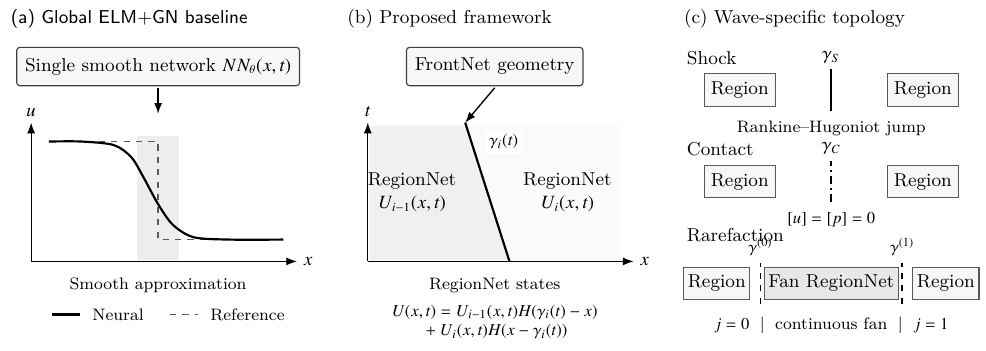}
  \caption{Wave-aware neural representation of shocks, contacts, and rarefactions.}
  \label{fig:wave-interface-architecture}
\end{figure}

To address these challenges, we propose a wave-family-aware (WFA) neural method with event-driven topology reconstruction (Fig.~\ref{fig:wave-interface-architecture}). The method employs FrontNets to represent moving wave interfaces and RegionNets to approximate smooth regional solutions using ELM-based fixed features. FanNets and CompoundNets provide specialized representations for rarefaction fans and compound shock--rarefaction waves, respectively. Wave formation and interactions are handled by reconstructing the interface--region decomposition according to the evolving wave configuration. Numerical experiments demonstrate improved accuracy over the tested neural baselines and competitive performance with WENO5-Z on selected benchmarks.

The main contributions of this work are summarized as follows.

\begin{enumerate}
\item We develop a wave-family-aware neural framework for hyperbolic conservation laws, with distinct representations for shocks, contact discontinuities, rarefaction fans, and compound waves. The framework incorporates wave-specific constraints through endpoint-matched fan approximations and coupled shock--rarefaction representations.

\item We introduce an event-driven topology reconstruction algorithm that updates the interface--region decomposition as waves form and interact. By combining local Riemann reconstruction with prescribed characteristic continuation rules, the method adapts the neural representation to changes in wave configurations.

\item We implement the framework using fixed-feature ELMs and damped Gauss--Newton optimization. Numerical experiments on scalar conservation laws, shallow-water and Euler systems, and a coplanar magnetohydrodynamic problem assess its accuracy, interface tracking, and treatment of wave interactions.
\end{enumerate}

%
%Our main contributions in this paper are as follows.
%\begin{enumerate}
%  \item  We construct a wave-family-aware neural representation with individual
%shock and contact interfaces and endpoint-matched rarefaction regions and compound waves.
%We also construct geometric FanNet coordinates from the normal fibers of
%the initial interface, a choice that facilitates extension to higher-dimensional
%scalar problems.
% \item We develop an event-driven algorithm for wave birth and interface
%interactions, with local Riemann reconstruction for discontinuity
%collisions and characteristic continuation for events involving continuous
%fronts.
%\item  We implement an ELM method with damped Gauss--Newton (GN)
%optimization of the output coefficients against the regional and interface
%collocation residuals.
%\item  We assess field and interface errors, event localization, and computational
%cost on Burgers, shallow-water, and Euler benchmarks and test the representation
%of a compound wave in ideal magnetohydrodynamics.
%\end{enumerate}

The rest of the paper is organized as follows. Section~\ref{sec:problem} fixes the wave notation and structure, Section~\ref{sec:method} constructs the regional and interface models in Riemann problems, and Section~\ref{sec:events} describes wave birth and interaction updates. Section~\ref{sec:experiments} presents the numerical results. \ref{app:elm} gives the network and experiment configurations, and \ref{app:wave-probe-validation} reports the validation of the candidate wave classifier.

\section{Problem Formulation and Wave Structure}
\label{sec:problem}

We consider the one-dimensional system of conservation laws
\begin{equation}
  \frac{\partial \mathbf U}{\partial t}+\frac{\partial \mathbf F(\mathbf U)}{\partial x}=0, \qquad (x,t)\in\Omega\times[0,T],
  \label{eq:conservation-law}
\end{equation}
where $\mathbf U=\mathbf U(x,t)$ denotes the vector of conserved variables
and $\mathbf F(\mathbf U)$ is the flux.
In a smooth region,
\eqref{eq:conservation-law} may equivalently be written as
\begin{equation}
  \frac{\partial \mathbf U}{\partial t}+\mathbf A(\mathbf U)\frac{\partial \mathbf U}{\partial x}=0, \qquad \mathbf A(\mathbf U)=\frac{\mathrm d\mathbf F}{\mathrm d\mathbf U}.
  \label{eq:quasilinear-form}
\end{equation}
Let $\mathcal D\subset\mathbb R^m$ be an open admissible state set and assume
$\mathbf F\in C^2(\mathcal D;\mathbb R^m)$. Hyperbolicity means that
$\mathbf A(\mathbf U)$ has real eigenvalues and a complete set of right
eigenvectors for $\mathbf U\in\mathcal D$.

We use $\mathbf U_i(x,t)$ for the solution in the $i$th smooth region
$\Omega_i$. A discontinuous interface $\gamma_i(t)$ separates
$\mathbf U_{i-1}$ from $\mathbf U_i$. For a rarefaction occupying region $i$, let $k(i)$ denote its characteristic
family. The labels $j=0$ and $j=1$ identify its spatially left and right boundaries,
$\gamma_i^{(0)}(t)<\gamma_i^{(1)}(t)$ after separation. In two dimensions the two endpoints are ordered along the
oriented local fan fiber. They enclose
$\mathbf U_i^{\mathrm{Rare}}$, flanked by $\mathbf U_{i-1}$ and
$\mathbf U_{i+1}$; the subscript $i$ labels regional position. In the global spatial ordering used in Section~\ref{subsec:decomposition},
\[
 \gamma_i^{(0)}=\gamma_i,\qquad
 \gamma_i^{(1)}=\gamma_{i+1},\qquad
 \mathbf U_i^{\mathrm{Rare}}=\mathbf U_i.
\]

For a discontinuous interface $x=\gamma_i(t)$, conservation requires the Rankine--Hugoniot relation
\begin{equation}
  \gamma_i'(t)\bigl(\mathbf U_{i-1}(\gamma_i(t),t)-\mathbf U_i(\gamma_i(t),t)\bigr)
  =\mathbf F\bigl(\mathbf U_{i-1}(\gamma_i(t),t)\bigr)-\mathbf F\bigl(\mathbf U_i(\gamma_i(t),t)\bigr).
  \label{eq:rh}
\end{equation}
Thus, the propagation speed of a discontinuous wave is coupled to the two adjacent traces. For an Euler contact discontinuity, let $u^\pm$ denote the normal velocities on the two sides of an interface and write $[q]=q^+-q^-$. The interface moves with the fluid, and the normal velocity and pressure satisfy
\begin{equation}
  \gamma_i'(t)=u^-=u^+,\qquad [p]=0.
  \label{eq:contact-conditions}
\end{equation}
The density may jump. These conditions supplement the conservation relation \eqref{eq:rh}.

In ideal MHD, the solenoidal constraint requires $[B_n]=0$, where $B_n$ is the magnetic field normal to the interface. The remaining jump conditions depend on the discontinuity type and must be derived from the full MHD Rankine--Hugoniot relations. In particular, a material contact with $B_n\ne0$ has continuous velocity, pressure, and magnetic field, while its density may jump. For a tangential discontinuity, $B_n=0$ and $u_n^-=u_n^+=\gamma_i'(t)$; the tangential velocity and magnetic field may jump, but the total pressure satisfies $[p+|\mathbf B_t|^2/2]=0$ in the normalization used here. The nonzero-$B_n$ contact conditions used for the selected Brio--Wu branch are specified in \eqref{eq:brio-contact-conditions}.

Rarefaction waves are governed instead by characteristic propagation at their two boundaries. For a rarefaction of family $k(i)$, the ordered left and right boundaries satisfy
\begin{equation}
  \dfrac{\mathrm d}{\mathrm d t}\gamma_i^{(j)}(t)
  =\lambda_{k(i)}\!\left(\mathbf U_{i-1+2j}\bigl(\gamma_i^{(j)}(t),t\bigr)\right),
  \qquad j=0,1.
  \label{eq:rarefaction-speeds}
\end{equation}
The region between these curves is the rarefaction fan $\mathbf U^{\mathrm{Rare}}_i$.

Although a rarefaction is continuous across its two boundaries, it is generally not $C^1$ across these boundaries. This point is already visible for the scalar Burgers equation with $u_L<u_R$, whose self-similar rarefaction for $t>0$ is
\begin{equation}
  u(x,t)=
  \begin{cases}
    u_L, & x\leq u_Lt,\\
    x/t, & u_Lt<x<u_Rt,\\
    u_R, & x\geq u_Rt.
  \end{cases}
  \label{eq:burgers-rarefaction-regularity}
\end{equation}
The state is continuous at $x=u_Lt$ and $x=u_Rt$, but its spatial
derivative changes from $0$ in the exterior constant states to $1/t$
inside the fan. Hence $u_x$ has jumps at the fan boundaries, and the
solution is typically $C^0$ but not $C^1$ there. Analogous derivative
mismatches arise at the boundaries of system rarefactions,
even though the relevant state trace remains
continuous \cite{LeVeque2002}. A related construction is used for compound
waves, where an additional shock interface and a one-sided trace must be represented.

This loss of $C^1$ regularity motivates a separate representation of the
rarefaction interior. A single smooth regional approximation spanning an
exterior state and the fan would have to smooth the derivative kink at a
characteristic boundary. Instead, the proposed decomposition places the
fan in its own region, represents both boundaries explicitly, and matches
the state continuously at those boundaries. The characteristic-speed relations
in \eqref{eq:rarefaction-speeds} then constrain the fan boundaries.
The explicit interface representation provides a basis for handling interactions
among different wave families \cite{HoldenRisebro2015}.

\section{Wave-aware representation and losses}
\label{sec:method}

We first specify the regional solution and wave-dependent interface
constraints. A two-dimensional scalar extension follows.
Discontinuous fronts couple regional traces through conservation and wave-specific
admissibility or contact conditions. Continuous rarefaction boundaries instead couple an
endpoint-matched fan to the exterior states through characteristic propagation.
These constraints are incorporated through wave-specific residual terms, as detailed below.

\subsection{One-dimensional cases}

\subsubsection{Wave-aware regional decomposition}
\label{subsec:decomposition}

The method represents the solution by a collection of locally smooth regional networks and a wave-family-aware interface topology. Let $N_s$, $N_c$, $N_r$ and $N_{\text{com}}$ denote the numbers of shocks, contact discontinuities, rarefaction waves and compound waves, respectively. These counts are mutually exclusive: $N_s$ and $N_r$ exclude the attached shocks and rarefaction fans already counted as components of the $N_{\text{com}}$ compound waves. Since a shock or contact is represented by one interface, a rarefaction by two characteristic boundaries and a compound wave is bounded by a characteristic boundary and a shock, the number of active interfaces is
\begin{equation}
  N_\Gamma=N_s+N_c+2N_r+2N_{\text{com}},
  \qquad
  N_\Omega=N_\Gamma+1,
  \label{eq:topology-count}
\end{equation}
where $N_\Omega$ is the number of smooth regions. Write $\gamma_0=x_{\min}$ and
$\gamma_{N_\Gamma+1}=x_{\max}$ for the fixed domain boundaries, so
$\gamma_1,\ldots,\gamma_{N_\Gamma}$ are learned wave interfaces. On an open fixed-topology
interval after interface separation and before the next event, their spatial ordering is
\begin{equation}
  \gamma_0(t)<\gamma_1(t)<\cdots<\gamma_{N_\Gamma}(t)<\gamma_{N_\Gamma+1}(t).
  \label{eq:interface-ordering}
\end{equation}
At a wave-birth or interaction time, the participating interfaces may
coincide and the corresponding regional width may be zero.
For the region between $\gamma_i$ and $\gamma_{i+1}$, let $\mathbf U_i(x,t)$ be a smooth neural approximation. The piecewise solution is reconstructed as
\begin{equation}
  \mathbf U(x,t)=\sum_{i=0}^{N_\Gamma} \mathbf U_i(x,t)
  \left[H\bigl(x-\gamma_i(t)\bigr)-H\bigl(x-\gamma_{i+1}(t)\bigr)\right],
  \label{eq:regional-reconstruction}
\end{equation}
where $H$ is the Heaviside function. Thus, neural approximation is used only within regions that are intended to be smooth, while the wave geometry is carried by the interfaces.
Within each smooth region, fixed-feature ELMs approximate the state, and damped
Gauss--Newton optimization updates their output coefficients.

% At each initial singular point, the local Riemann-wave pattern fixes the corresponding initial interface topology. For multi-jump data, these local patterns are combined in spatial order; the initial regions are then created according to \eqref{eq:topology-count}. For a discontinuous interface, the subsequent propagation is constrained by the Rankine--Hugoniot relation; hence the initial topology specifies the wave family and number of interfaces, whereas the interface trajectories are determined together with the regional states.

\subsubsection{Shock and contact interfaces}
\label{subsec:wave-representations}

A shock or a contact discontinuity separating $\mathbf U_{i-1}$ and $\mathbf U_i$ is represented by one FrontNet $\gamma_i(t)$. Its two traces are evaluated as $\mathbf U_{i-1}(\gamma_i(t),t)$ and $\mathbf U_i(\gamma_i(t),t)$. For either type of discontinuity, conservation is imposed through the Rankine--Hugoniot residual
\begin{equation}
\begin{aligned}
  \mathcal L_{\mathrm{RH},i}
  =\bigl\|\bigl(\mathbf U_{i-1}(\gamma_i(t),t)-\mathbf U_i(\gamma_i(t),t)\bigr)\gamma_i'(t)-\bigl(\mathbf F(\mathbf U_{i-1}(\gamma_i(t),t))-\mathbf F(\mathbf U_i(\gamma_i(t),t))\bigr)\bigr\|^2.
\end{aligned}
  \label{eq:method-rh-loss}
\end{equation}
For a shock of characteristic family $k(i)$, the compressive Lax inequalities are penalized at the interface traces by
\begin{equation*}
  \mathcal L_{\mathrm{Lax},i} = \left\|\operatorname{ReLU}\!\left(\gamma_i'(t)-\lambda_{k(i)}(\mathbf U_{i-1}(\gamma_i(t),t))\right)\right\|^2
  +\left\|\operatorname{ReLU}\!\left(\lambda_{k(i)}(\mathbf U_i(\gamma_i(t),t))-\gamma_i'(t)\right)\right\|^2.
\end{equation*}
For a shock, we set $\mathcal L_{\mathrm{shock},i}=\omega_{\text{RH,i}}\mathcal L_{\mathrm{RH},i}+\omega_{\text{Lax,i}}\mathcal L_{\mathrm{Lax},i}$. For an Euler contact discontinuity, the normal velocity and pressure remain continuous while the density may jump. Accordingly, in addition to \eqref{eq:method-rh-loss}, we impose
\begin{equation}
\begin{aligned}
  \mathcal L_{\mathrm{contact},i}
  ={}\mathcal L_{\mathrm{RH},i}
  +\left\|u_{i-1}(\gamma_i(t),t)-u_i(\gamma_i(t),t)\right\|^2+\left\|p_{i-1}(\gamma_i(t),t)-p_i(\gamma_i(t),t)\right\|^2.
\end{aligned}
  \label{eq:contact-loss}
\end{equation}
This distinguishes the Euler contact representation from a shock while retaining the common conservation constraint. For the Brio--Wu MHD contact, the additional residuals enforce the conditions in \eqref{eq:brio-contact-conditions} together with the full MHD Rankine--Hugoniot residual.

\subsubsection{Rarefaction boundaries and interior FanNet representation}

A rarefaction of family $k(i)$ is represented by its ordered left boundary $\gamma_i^{(0)}(t)$,
right boundary $\gamma_i^{(1)}(t)$, and the continuous region FanNet $\mathbf U_i^{\mathrm{Rare}}$
between them, flanked by $\mathbf U_{i-1}$ and $\mathbf U_{i+1}$. In the global ordering
\eqref{eq:interface-ordering}, these two consecutive interfaces are $\gamma_i$ and
$\gamma_{i+1}$; the fan branch $\mathbf U_i$ in \eqref{eq:regional-reconstruction} is
precisely $\mathbf U_i^{\mathrm{Rare}}$. We use the normalized fan coordinate
\begin{equation}
  \xi=\frac{x-\gamma_i^{(0)}(t)}{\gamma_i^{(1)}(t)-\gamma_i^{(0)}(t)},
  \qquad
  \xi=0\ \text{on}\ \gamma_i^{(0)},
  \quad
  \xi=1\ \text{on}\ \gamma_i^{(1)}
  \label{eq:method-fan-coordinate}
\end{equation}
to impose continuity at the boundaries and represent discontinuity of its derivatives naturally.
Then the rarefaction state is parameterized by
\begin{equation}
\begin{aligned}
  \mathbf U_i^{\mathrm{Rare}}(x,t)=\mathbf U_{i-1}(\gamma_i^{(0)}(t),t)(1-\xi)
  +\mathbf U_{i+1}(\gamma_i^{(1)}(t),t)\xi+\xi(1-\xi)NN_\theta(\xi,t).
\end{aligned}
  \label{eq:rarefaction-representation}
\end{equation}
Consequently, the endpoint values are matched identically:
\begin{equation}
\begin{aligned}
  \mathbf U_i^{\mathrm{Rare}}(\gamma_i^{(0)}(t),t)&=\mathbf U_{i-1}(\gamma_i^{(0)}(t),t),\\
  \mathbf U_i^{\mathrm{Rare}}(\gamma_i^{(1)}(t),t)&=\mathbf U_{i+1}(\gamma_i^{(1)}(t),t).
\end{aligned}
  \label{eq:rarefaction-endpoints}
\end{equation}
The two boundaries must remain ordered while the fan is active.

The endpoint interpolation in \eqref{eq:rarefaction-representation} does not restrict the fan to a linear
state profile: the correction $\xi(1-\xi)NN_\theta(\xi,t)$ can represent nonlinear interior variation
while preserving the two endpoint traces. The PDE residual constrains that variation inside the fan.

For a rarefaction of family $k(i)$, the two boundaries satisfy the characteristic-speed constraint
\begin{equation}
  \mathcal L_{\mathrm{Rare},i}
  =\sum_{j=0}^{1}
  \left\|
  \dfrac{\mathrm d}{\mathrm d t}\gamma_i^{(j)}(t)-
  \lambda_{k(i)}\!\left(\mathbf U_{i-1+2j}(\gamma_i^{(j)}(t),t)\right)
  \right\|^2.
  \label{eq:method-rarefaction-loss}
\end{equation}

\subsubsection{Compound wave representation}

CompoundNet represents a shock attached to a rarefaction of characteristic
family $k(i)$, where $i$ labels the fan region and $k(i)$ identifies the
characteristic family. For the orientation considered here,
$\gamma_i^{(0)}=\gamma_i$ is the left boundary shared by the shock and fan,
and $\gamma_i^{(1)}=\gamma_{i+1}$ is the right characteristic boundary.
The fan occupies region $i$, with $\mathbf U_i^{\mathrm{Compound}}=\mathbf U_i$;
the adjacent exterior regions are $\mathbf U_{i-1}$ and $\mathbf U_{i+1}$.
A TraceNet $\mathbf v_i(t)$ supplies the conserved state immediately to the
right of the attached shock, on the fan side:
\[
 \mathbf v_i(t)=\lim_{x\downarrow\gamma_i^{(0)}(t)}
 \mathbf U_i^{\mathrm{Compound}}(x,t).
\]
The left trace at this shock is
$\mathbf U_{i-1}(\gamma_i^{(0)}(t),t)$, evaluated from region $i-1$.
The fan-side state is represented as
\begin{equation}
\begin{aligned}
  \mathbf U_i^{\mathrm{Compound}}(x,t)=&\mathbf v_i(t)(1-\xi)
  +\mathbf U_{i+1}(\gamma_i^{(1)}(t),t)\xi+\xi(1-\xi)NN_\theta(\xi,t),\\
  \xi=&\frac{x-\gamma_i^{(0)}(t)}{\gamma_i^{(1)}(t)-\gamma_i^{(0)}(t)}.
\end{aligned}
  \label{eq:compound-fan-representation}
\end{equation}
Thus the left endpoint is the fan-side shock trace, whereas the right
endpoint matches the exterior state continuously.
The compound-wave residual enforces conservation across the attached shock,
sonic attachment on its fan side, and propagation of the right rarefaction boundary:
\begin{equation}
\begin{aligned}
  \mathcal L_{\mathrm{compound},i}={}&
  \left\|
    (\gamma_i^{(0)})'(t)
       \bigl(\mathbf v_i(t)-\mathbf U_{i-1}(\gamma_i^{(0)}(t),t)\bigr)-\bigl(\mathbf F(\mathbf v_i(t))
              -\mathbf F(\mathbf U_{i-1}(\gamma_i^{(0)}(t),t))\bigr)\right\|^2\\
  &+\left\|(\gamma_i^{(0)})'(t)-\lambda_{k(i)}(\mathbf v_i(t))\right\|^2\\
  &+\left\|(\gamma_i^{(1)})'(t)
       -\lambda_{k(i)}\!\left(\mathbf U_{i+1}(\gamma_i^{(1)}(t),t)\right)\right\|^2.
\end{aligned}
  \label{eq:method-compound-loss}
\end{equation}

\subsubsection{Physics constraints and objective}
\label{subsec:objective}

Within each smooth region, the conservation law is imposed through a PDE residual,
together with the applicable initial and boundary conditions.
Let $\mathcal L_{\mathrm{PDE},i}$, $\mathcal L_{\mathrm{IC},i}$, and
$\mathcal L_{\mathrm{BC},i}$ denote the corresponding residual terms for region $i$.

The objective for a fixed active topology is assembled as
\begin{equation}
\begin{aligned}
  \mathcal L={}&\sum_{i=0}^{N_\Omega-1}\left(
  \omega_{\mathrm{PDE},i}\mathcal L_{\mathrm{PDE},i}
  +\omega_{\mathrm{IC},i}\mathcal L_{\mathrm{IC},i}
  +\omega_{\mathrm{BC},i}\mathcal L_{\mathrm{BC},i}\right)+\sum_{i\in\mathcal I_s}\omega_{\mathrm{shock},i}\mathcal L_{\mathrm{shock},i}\\
  &+\sum_{i\in\mathcal I_c}\omega_{\mathrm{contact},i}\mathcal L_{\mathrm{contact},i}+\sum_{i\in\mathcal I_r}\omega_{\mathrm{Rare},i}\mathcal L_{\mathrm{Rare},i}+\sum_{i\in\mathcal I_{\text{com}}}\omega_{\mathrm{compound},i}\mathcal L_{\mathrm{compound},i},
\end{aligned}
  \label{eq:total-loss}
\end{equation}
where $\mathcal I_s$, $\mathcal I_c$, $\mathcal I_r$ and $\mathcal I_{\text{com}}$ are the active shock, contact, rarefaction and compound wave index sets.
Moreover, each residual norm is evaluated via Monte Carlo sampling in the corresponding region or on the corresponding interface.

\subsection{Two-dimensional scalar extension}
\label{subsec:multidimensional-extension}

For a two-dimensional scalar conservation law, write $\mathbf f(u)=(f(u),g(u))$ and $\mathbf c(u)=\mathrm d\mathbf f/\mathrm du=(f'(u),g'(u))$. An interface is represented as the zero set of a level-set function, as in implicit front tracking \cite{OsherSethian1988}:
\begin{equation}
  \begin{cases}
    \dfrac{\partial u}{\partial t}+\dfrac{\partial f(u)}{\partial x}+\dfrac{\partial g(u)}{\partial y} = 0,\\
    u(\mathbf x,0) = u_1, \text{ for } \phi_0 (\mathbf x) < 0,\\
    u(\mathbf x,0) = u_2, \text{ for } \phi_0 (\mathbf x) > 0,\\
  \end{cases}\
  \label{eq:2d-scalar-law}
\end{equation}

\begin{equation}
  \phi(\mathbf x,t)=\phi_0(\mathbf x)+t\,NN_\phi(\mathbf x,t),
  \qquad \Gamma(t)=\{\mathbf x:\phi(\mathbf x,t)=0\}.
  \label{eq:level-set-representation}
\end{equation}
The discontinuous-interface constraint becomes
\begin{equation}
  \mathcal L_{\mathrm{Shock}}
  =\left\|
  \frac{\partial}{\partial t}\phi\cdot(u_{i-1}-u_i)+\nabla\phi\cdot\bigl(\mathbf f(u_{i-1})-\mathbf f(u_i)\bigr)
  \right\|^2,
  \label{eq:multidimensional-shock-loss}
\end{equation}
whereas the two boundaries of a scalar rarefaction satisfy
\begin{equation}
  \mathcal L_{\mathrm{Rare}}
  =\sum_{j=0}^{1}\left\|
  \frac{\partial}{\partial t}\phi^{(j)}+\mathbf c(u_{i-1+2j})\cdot\nabla\phi^{(j)}
  \right\|^2,
  \qquad \mathbf c(u)=\frac{\mathrm d\mathbf f}{\mathrm du}(u).
  \label{eq:multidimensional-rarefaction-loss}
\end{equation}
The continuous fan is parameterized using either characteristic fibers or geometric normal fibers. Both constructions match the neighboring traces at both boundaries.

\subsubsection{Characteristic fan coordinates: based on equation structure}
\label{subsubsec:characteristic-fan}

When the characteristic geometry is available explicitly, it provides a physics-informed coordinate system for the rarefaction interior. For symmetric two-dimensional Burgers fluxes $f(u)=g(u)=u^2/2$, the characteristic equations are
\begin{equation}
  \frac{\mathrm dx}{\mathrm dt}=u,
  \qquad
  \frac{\mathrm dy}{\mathrm dt}=u,
  \qquad
  \frac{\mathrm du}{\mathrm dt}=0.
  \label{eq:2d-burgers-characteristics}
\end{equation}
Thus $x-y$ is invariant along a characteristic. We introduce the characteristic coordinates
\begin{equation}
  s=\frac{x+y}{2},
  \qquad
  r=\frac{x-y}{2}.
  \label{eq:characteristic-coordinates}
\end{equation}
For a point $P=(x,y,t)$ inside a rarefaction fan, $r_P=(x-y)/2$ identifies its characteristic fiber. On a local chart where this fiber meets each boundary once and the intersections are distinct, they are obtained from
\begin{equation}
  \phi^{(j)}\bigl(s+r_P,s-r_P,t\bigr)=0
  \quad\Longrightarrow\quad
  s=s^{(j)}(r_P,t),
  \qquad j=0,1.
  \label{eq:characteristic-fan-intersections}
\end{equation}
The normalized characteristic-fan coordinate is then
\begin{equation}
  \eta=\frac{s-s^{(0)}(r_P,t)}{s^{(1)}(r_P,t)-s^{(0)}(r_P,t)},
  \qquad
  \eta=0\ \text{on}\ \phi^{(0)}=0,
  \quad
  \eta=1\ \text{on}\ \phi^{(1)}=0.
  \label{eq:characteristic-fan-coordinate}
\end{equation}
Here $r$ selects the spatial characteristic fiber $x-y=2r$, and $\eta$ measures normalized position between its two fan-boundary intersections at fixed time. Equation~\eqref{eq:2d-burgers-characteristics} supplies the trajectory ODEs within these fibers.

The limitation is that such coordinates require characteristic curves to be available before the state has been resolved. More generally, for
\begin{equation}
  u_t+f(u)_x+g(u)_y=0,
  \label{eq:general-2d-scalar-law}
\end{equation}
the characteristics satisfy
\begin{equation}
  \frac{\mathrm dx}{\mathrm dt}=f'(u),
  \qquad
  \frac{\mathrm dy}{\mathrm dt}=g'(u),
  \qquad
  \frac{\mathrm du}{\mathrm dt}=0.
  \label{eq:general-scalar-characteristics}
\end{equation}
For example, if $f(u)=u^2/2$ and $g(u)=u^3/3$, then $x-ut$ and $y-u^2t$ are constant along a characteristic. Although these relations are explicit once the characteristic state is known, its value and the corresponding intersections with the two fan boundaries are not available a priori. The construction of a globally useful characteristic coordinate is therefore coupled to the unknown solution, which is substantially more difficult than in the symmetric Burgers case.

\subsubsection{Geometric fan coordinates: based on initial interface}
\label{subsubsec:curved-rarefaction}

We next describe the geometric construction used for a curved initial interface. Consider the
two-dimensional Burgers equation~\eqref{eq:2d-scalar-law}
with the initial interface
\begin{equation}
  \Gamma_0=\{(x,y):\phi_0(x,y)=0\}.
  \label{eq:circular-level-set}
\end{equation}
Here $\phi_0$ is a smooth defining function with $\nabla\phi_0\ne0$ on $\Gamma_0$; the two initial states are assigned on $\phi_0<0$ and $\phi_0>0$ as in \eqref{eq:2d-scalar-law}. The circular example uses $\phi_0=(x-1)^2+(y-1)^2-R^2$, with $R=0.5$ and the specific two-sided initial data given in \eqref{eq:exp-2d-burgers-circle-ic}.
Assume a rarefaction is generated from $\Gamma_0$, parameterized by $\alpha$ through
\begin{equation}
  \mathbf X_0(\alpha)=
  \left(x_1(\alpha),x_2(\alpha)
  \right), \quad \text{s.t.} \quad \phi_0(\mathbf X_0(\alpha))=0.
  \label{eq:circle-arc-parameterization}
\end{equation}
For a point $(x,y)$ in a tubular neighborhood of $\Gamma_0$,
introduce $\rho$ as the signed displacement along the outward normal and $\alpha$ labels the normal fiber. Equivalently, the local coordinate map is
\begin{equation}
  \mathbf X(\alpha,\rho)=\mathbf X_0(\alpha)+\rho \mathbf n(\alpha),
  \qquad \mathbf n(\alpha)\perp \mathbf X_0'(\alpha).
  \label{eq:normal-fiber-map}
\end{equation}
%   \rho=\sqrt{(x-1)^2+(y-1)^2}-R.
%   \label{eq:circle-coordinate-transform}
% \end{equation}
% with the circular initial discontinuity
% \begin{equation}
%   \phi_0(x,y)=(x-1)^2+(y-1)^2-R^2,
%   \qquad R=0.5.
%   \label{eq:circular-level-set}
% \end{equation}
% Assume a rarefaction is generated from the initial curve $\Gamma_0$, which is parameterized by arc coordinate $\alpha$ through
% \begin{equation}
%   \mathbf X_0(\alpha)=
%   \left(
%   1+R\cos\left(\frac{\alpha}{R}-\pi\right),
%   1+R\sin\left(\frac{\alpha}{R}-\pi\right)
%   \right).
%   \label{eq:circle-arc-parameterization}
% \end{equation}
% For a point $(x,y)$ in a tubular neighborhood of $\Gamma_0$, introduce
% \begin{equation}
%   \theta=\operatorname{atan2}(y-1,x-1),
%   \qquad
%   \alpha=R(\theta+\pi),
%   \qquad
%   \rho=\sqrt{(x-1)^2+(y-1)^2}-R.
%   \label{eq:circle-coordinate-transform}
% \end{equation}
% Thus, $\rho$ is the signed displacement along the outward normal and $\alpha$ labels the normal fiber. Equivalently, the local coordinate map is
% \begin{equation}
%   \mathbf X(\alpha,\rho)=\mathbf X_0(\alpha)+\rho \mathbf n(\alpha),
%   \qquad \mathbf n(\alpha)\perp \mathbf X_0'(\alpha).
%   \label{eq:normal-fiber-map}
% \end{equation}

For a rarefaction generated from $\Gamma_0$, the two evolving boundaries are described by the normal displacements $\rho^{(0)}(\alpha,t)$ and $\rho^{(1)}(\alpha,t)$:
\begin{equation}
  X^{(j)}(\alpha,t)=X_0(\alpha)+\rho^{(j)}(\alpha,t)n(\alpha),
  \qquad j=0,1.
  \label{eq:curved-fan-boundaries}
\end{equation}
Their level-set functions can be written as
\begin{equation}
  \phi^{(j)}(x,y,t)=\rho-\rho^{(j)}(\alpha,t),
  \qquad j=0,1.
  \label{eq:curved-fan-level-sets}
\end{equation}
For every fixed $\alpha$, the coordinate along the fiber is normalized by
\begin{equation}
  \eta=\frac{\rho-\rho^{(0)}(\alpha,t)}
  {\rho^{(1)}(\alpha,t)-\rho^{(0)}(\alpha,t)}.
  \label{eq:curved-fan-coordinate}
\end{equation}
The rarefaction state is then represented by
\begin{equation}
\begin{aligned}
  u^{\mathrm{Rare}}(\alpha,\eta,t)={}&
  (1-\eta)u_L(X^{(0)}(\alpha,t),t)
  +\eta u_R(X^{(1)}(\alpha,t),t)+\eta(1-\eta)NN^{\mathrm{Rare}}(\alpha,\eta,t).
\end{aligned}
  \label{eq:curved-rarefaction-representation}
\end{equation}
The factor $\eta(1-\eta)$ preserves the endpoint states at both boundaries,
while allowing a nonlinear profile inside the fan. Each $j$ term is evaluated at $X^{(j)}(\alpha,t)$, with $u=u_L(X^{(0)}(\alpha,t),t)$ for $j=0$ and $u=u_R(X^{(1)}(\alpha,t),t)$ for $j=1$, equal to the corresponding fan endpoint traces. The boundary residual in \eqref{eq:multidimensional-rarefaction-loss} specializes to
\begin{equation}
  \mathcal L_{\mathrm{Rare}}
  =\sum_{j=0}^{1}
  \left\|
  \phi_t^{(j)}+f'(u)\phi_x^{(j)}+g'(u)\phi_y^{(j)}
  \right\|^2.
  \label{eq:circular-rarefaction-loss}
\end{equation}
Equations \eqref{eq:circular-level-set}--\eqref{eq:circular-rarefaction-loss} provide the coordinate transformation and interface constraints used for the curved scalar rarefaction example.

\begin{figure}[!htbp]
  \centering
  \includegraphics[width=0.85\linewidth]{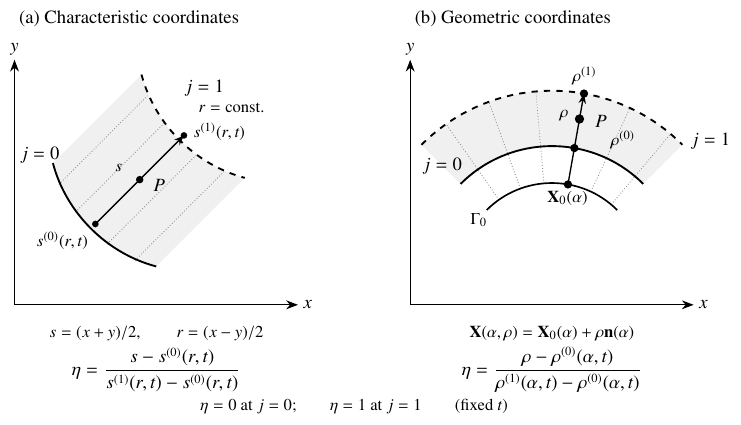}
  \caption{Characteristic and geometric normal coordinates for two-dimensional rarefaction fans.}
  \label{fig:fan-coordinate-comparison}
\end{figure}

Characteristic coordinates incorporate the known characteristic ODE structure, whereas geometric normal coordinates use the initial-interface chart without requiring prescribed characteristic curves. The latter offers a geometric route to more general scalar fluxes and higher-dimensional interfaces; both constructions retain the characteristic boundary constraint \eqref{eq:multidimensional-rarefaction-loss} and continuous endpoint matching. Figure~\ref{fig:fan-coordinate-comparison} compares the two charts at a fixed time.

\section{Event-driven wave interactions}
\label{sec:events}
\label{sec:interactions}

The regional representation in Section~\ref{sec:method} is evolved on
successive intervals with fixed interface connectivity. At a detected
pairwise collision in one dimension, the controller selects a local
update according to the types of the incoming interfaces. A collision
of two discontinuities is resolved by a local Riemann problem with the
exterior traces as data. When a continuous characteristic interface
participates, the controller applies the transmission or reflection
rule for the detected event and reconnects the affected regions.

\subsection{Learning characteristic maps}

Initial wave identification and shock-birth detection use characteristic maps
in smooth regions. These maps are learned by minimizing the characteristic residual
\begin{equation}
  \mathcal L_{\mathrm{coor},i}=\left\|
  \frac{\partial}{\partial t}X_k-\lambda_k(\mathbf U_i(X_k(\xi,t),t))
  \right\|^2,
  \qquad
  X_k(\xi,0)=\xi
  \label{eq:characteristic-loss}
\end{equation}
for smooth region $i$ and characteristic family $k$. The characteristic coordinates are
then used to detect the shock-birth event.

\subsection{Candidate wave identification via characteristic projection}
\label{subsec:initial-identification}
\label{subsubsec:characteristic-wave-identification}

The event controller requires an initial wave configuration.
This subsection describes an optional procedure for proposing that input before event
detection. For the non-vacuum shallow-water and ideal-gas Euler Riemann problems
considered here, wave types can be determined from classical physical criteria by
matching the entropy-admissible shock and rarefaction curves to compute the intermediate
states. In shallow water, the intermediate depth $h^*$ is compared with the exterior
depth $h_K$, $K\in\{L,R\}$: $h^*>h_K$ selects a shock and $h^*<h_K$ a rarefaction in the
corresponding family \cite[Chapter~13]{LeVeque2002}. For Euler, the same comparisons
between the common intermediate pressure $p^*$ and $p_K$ determine the acoustic wave types;
a density jump between the two intermediate states at common velocity and pressure
identifies a contact discontinuity \cite[Chapter~4]{Toro2009}.
These criteria provide a physics-based route to topology specification in classical Riemann solvers.

As a heuristic alternative when the initial system topology is not prescribed,
a coarse short-time PINN can supply candidate outer-wave labels through characteristic
projection, without using exact intermediate states as training targets.
Let $\widehat{\mathbf U}(x,t)$ be the coarse smooth prediction over a probe duration $T_p$. At each predicted admissible state, choose left and right eigenvectors of $\mathbf A$ satisfying $\mathbf l_k^{\mathsf T}\mathbf r_j=\delta_{kj}$, and decompose the spatial gradient \cite{LeVeque2002}:
\begin{equation}
  \partial_x\widehat{\mathbf U}
  =\sum_{j=1}^{m}\alpha_j\mathbf r_j,
  \qquad
  \alpha_j=\mathbf l_j^{\mathsf T}\partial_x\widehat{\mathbf U},
  \qquad
  b_k=(\nabla_{\mathbf U}\lambda_k\cdot\mathbf r_k)\alpha_k.
  \label{eq:probe-characteristic-projection}
\end{equation}
The distinction between the projected contribution and the full characteristic-speed gradient is
\begin{equation}
  \partial_x\lambda_k(\widehat{\mathbf U})
  =\sum_{j=1}^{m}(\nabla_{\mathbf U}\lambda_k\cdot\mathbf r_j)\alpha_j.
  \label{eq:probe-speed-gradient}
\end{equation}
For a smooth pure $k$-wave, the other modal components vanish, so $b_k=\partial_x\lambda_k$:
negative values indicate local characteristic compression and positive values
indicate expansion. For mixed waves, $b_k$ isolates the same-family term rather than the
cumulative influence of all families on a characteristic trajectory.

In primitive variables, with all quantities evaluated from the coarse prediction,
the shallow-water indicators are
\begin{equation}
  b_1=\frac34\left(u_x-\frac{c}{h}h_x\right),
  \qquad
  b_2=\frac34\left(u_x+\frac{c}{h}h_x\right),
  \qquad c=\sqrt{gh},
  \label{eq:probe-swe-indicators}
\end{equation}
and the ideal-gas Euler acoustic indicators are
\begin{equation}
  b_1=\frac{\gamma+1}{4}\left(u_x-\frac{p_x}{\rho c}\right),
  \qquad
  b_3=\frac{\gamma+1}{4}\left(u_x+\frac{p_x}{\rho c}\right),
  \qquad c=\sqrt{\frac{\gamma p}{\rho}}.
  \label{eq:probe-euler-indicators}
\end{equation}
These expressions follow by projecting onto the primitive-variable eigenvectors
\cite{LeVeque2002,Toro2009}.

Spatial quadrature over the probe domain $\Omega$ yields a normalized signed score and a cancellation diagnostic:
\begin{equation}
  S_k(t)=\frac{1}{v_{\mathrm{ref}}}\int_\Omega b_k(x,t)\,\mathrm dx,
  \qquad
  C_k(t)=\frac{\displaystyle\int_\Omega b_k(x,t)\,\mathrm dx}
  {\displaystyle\max\!\left\{\int_\Omega |b_k(x,t)|\,\mathrm dx,\varepsilon_C\right\}},
  \label{eq:probe-projection-scores}
\end{equation}
where $v_{\mathrm{ref}}=\max\{|u_L|+c_L,|u_R|+c_R\}>0$ is an initial-state speed scale and $\varepsilon_C>0$ is a small denominator floor with velocity units. For genuinely nonlinear families, assign the candidate label
\begin{equation}
  \widehat{\mathcal W}_k(t)=
  \begin{cases}
    \text{shock},&S_k\le-\tau_S\ \text{and}\ |C_k|\ge\tau_C,\\
    \text{rarefaction},&S_k\ge\tau_S\ \text{and}\ |C_k|\ge\tau_C,\\
    \text{unresolved},&\text{otherwise}.
  \end{cases}
  \label{eq:probe-candidate-label}
\end{equation}
In the auxiliary validation, $\tau_S=0.01$ and $\tau_C=0.15$ are fixed
before evaluation. We retain a shock or rarefaction label only if it
is returned at all three diagnostic times. \ref{app:wave-probe-validation}
reports the protocol and classification results.
Candidate labels guide RegionNet--FrontNet allocation, and
the resulting solution must also be checked for PDE and initial/boundary consistency,
Rankine--Hugoniot residuals, wave-specific continuity and characteristic constraints,
positivity, and entropy admissibility.

\subsection{Elementary event types}
We consider the following elementary events in hyperbolic initial-value problems.

\subsubsection{One-dimensional events}
\label{subsec:event-types}
\label{subsec:event-detection}

For each adjacent pair of active interfaces, define the gap
\begin{equation}
  g_{ij}(t)=\gamma_j(t)-\gamma_i(t)
  \label{eq:method-interface-gap}
\end{equation}
for wave interface $\gamma_{i,j}$.
An interface interaction occurs at $t_c$ when
\begin{equation}
  g_{ij}(t_c)=0.
  \label{eq:collision-condition}
\end{equation}
An admissible collision candidate is a first root of this gap within the current training
interval while both interfaces remain active and the gap is positive immediately before the
root.
If the incoming solution is refined on an event-localized window, the
candidate interaction time $t_c$ sets the upper collocation time. A
fixed-window fit can also supply the incoming trajectories for detection.
When more than one candidate event is detected, the controller selects the earliest
admissible event time. The controller uses the incoming configuration up to this time, so that
later candidates are reconsidered after the topology has been updated. This chronological rule prevents a topology
change caused by a later event from being applied before an earlier collision has altered the local wave pattern.

\begin{figure}[t]
  \centering
  \includegraphics[width=\linewidth]{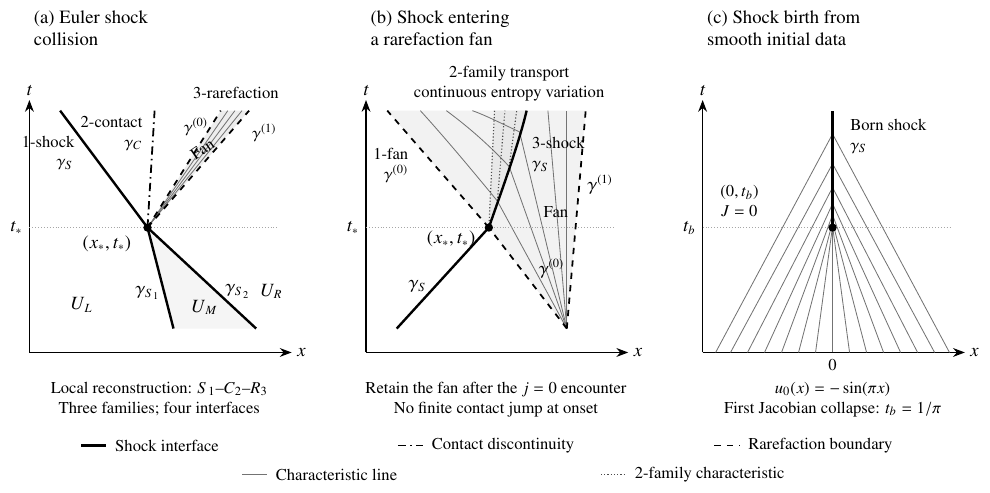}
  \caption{Wave interactions and shock birth in the $x$--$t$ plane.}
  \label{fig:wave-interaction-events}
\end{figure}

Figure~\ref{fig:wave-interaction-events}(a) illustrates an Euler
discontinuity collision and one admissible outgoing Riemann configuration
\cite{Toro2009}. Panel~(b) shows a shock entering a continuous fan. The
entropy variation within the fan is distributed behind the shock
\cite{Popov2007}. Panel~(c) shows smooth-data Burgers shock birth at the
first characteristic-map degeneracy.
Table~\ref{tab:burgers-events} lists the elementary events and their
updates. At a pairwise interface collision, the presence of a continuous
characteristic front selects the characteristic continuation rule.
Shock birth in a smooth region is detected separately.

Smooth shock birth is monitored through an auxiliary characteristic map \eqref{eq:characteristic-loss} in
a smooth Burgers region. Let $[t_0,t_p]$ be the trained smooth-stage interval
and let $\xi\in\mathcal I$ label its initial characteristic feet, where
$\mathcal I$ is a compact interval. The map and the smooth field
$\widehat u$ are jointly learned through the PDE, initial data, and
characteristic residuals. We use a time-dependent displacement rate,
\begin{equation}
 \begin{aligned}
 X_\phi(\xi,t)&=\xi+(t-t_0)N_\phi(\xi,t),\\
 r_{\mathrm{char}}(\xi,t)&=\partial_tX_\phi(\xi,t)
                         -\widehat u(X_\phi(\xi,t),t).
 \end{aligned}
 \label{eq:learned-birth-characteristic-map}
\end{equation}
Define
\begin{equation}
  J_\phi(\xi,t)=\partial_\xi X_\phi(\xi,t),
  \qquad
  j_\phi(t)=\min_{\xi\in\mathcal I}J_\phi(\xi,t).
  \label{eq:shock-birth-jacobian}
\end{equation}
For the exact scalar characteristic flow, a first interior compressive
degeneration of this Jacobian identifies classical breakdown\cite{LeVeque1992}.
The neural birth estimate is obtained directly from the first resolved
zero, with its mapped location,
\begin{equation}
 \begin{aligned}
 \widehat t_b&=\inf\{t>t_0:j_\phi(t)\leq0\},\\
 \xi_b&\in\mathop{\mathrm{arg\,min}}_{\xi\in\mathcal I}
                     J_\phi(\xi,\widehat t_b),
 \qquad \widehat x_b=X_\phi(\xi_b,\widehat t_b).
 \end{aligned}
 \label{eq:shock-birth-time}
\end{equation}
In computation, spatial sampling approximates the minimum, a temporal
scan brackets its first positive-to-nonpositive crossing, which is then
located by bisection.

For the two-stage smooth-data calculation, the estimate is used to
continue the solution from the learned slice at $t_p<\widehat t_b$.
The probe field and map are then frozen, and two new regional fields
$u_L,u_R$ and a trainable front are initialized by
\begin{equation}
 u_L(x,t_p)=u_R(x,t_p)=\widehat u(x,t_p),
 \qquad \gamma(t_p)=\widehat x_b.
 \label{eq:shock-birth-restart}
\end{equation}
The
Rankine--Hugoniot residual \eqref{eq:method-rh-loss} of the front
is activated only for $t\geq\widehat t_b$.
Scalar compression is penalized by the sampled mean of $\max\{0,u_R(\gamma(t),t)-u_L(\gamma(t),t)\}^2$ over the same interval, discouraging violations of $u_L\geq u_R$.

In Table~\ref{tab:burgers-events}, R, S, and C denote a rarefaction, a
shock, and a contact discontinuity, respectively, and $\gamma_{\rm char}$
denotes a continuous characteristic front.

\begin{table}[t]
  \centering
  \caption{Event detection, topology updates, and interface conditions.}
  \label{tab:burgers-events}
  \small
  \renewcommand{\arraystretch}{1.15}
  \setlength{\tabcolsep}{2pt}
  \begin{tabular}{p{0.18\textwidth}p{0.23\textwidth}p{0.31\textwidth}p{0.19\textwidth}}
    \hline
    \textbf{Event} & \textbf{Detection} & \textbf{Topology update} & \textbf{Interface dynamics}\\
    \hline
    Rarefaction formation & Initial wave identification & Create two FrontNets and one fan RegionNet & Characteristic speed\\
    Shock/contact formation & Initial wave identification & Create one FrontNet & RH condition\\
    Continuous-front encounter & $\gamma_{\rm char}(t_*)=\gamma_j(t_*)$ & Apply the transmission or reflection rule and reconnect the affected regions & Trace continuity and characteristic speed on continuous branches\\
    Two discontinuities collide & $\gamma_i(t_*)=\gamma_j(t_*)$ & Remove the colliding segments and assemble the outgoing local Riemann waves & Wave-specific interface constraints\\
    Smooth-data shock birth & First resolved zero $j_\phi(\widehat t_b)=0$ & Allocate one FrontNet and two new RegionNets from the learned slice at $t_p<\widehat t_b$ & RH and scalar compression for $t\geq\widehat t_b$\\
    Domain exit & $\gamma(t_e)=x_{\min}$ or $x_{\max}$ & Deactivate the front and merge neighboring regions & No interface loss after $t_e$\\
    \hline
  \end{tabular}
\end{table}

\subsubsection{Two-dimensional interface intersection}
\label{subsubsec:2d-interaction}

The level-set scalar extension of Section~\ref{subsec:multidimensional-extension} requires local deactivation of collided interface portions, rather than termination of an entire curve. For two parent interfaces $\Gamma_i$ and $\Gamma_{i+1}$ represented by
\begin{equation}
  \Gamma_i:\phi_i(x,y,t)=0,
  \qquad
  \Gamma_{i+1}:\phi_{i+1}(x,y,t)=0,
  \label{eq:parent-level-sets}
\end{equation}
an interaction point is a common root $(x_*,y_*,t_*)$ satisfying
\begin{equation}
  \phi_i(x_*,y_*,t_*)=0,
  \qquad
  \phi_{i+1}(x_*,y_*,t_*)=0.
  \label{eq:2d-intersection-point}
\end{equation}
The entry and exit times of the intersection inside the computational domain are defined by
\begin{equation}
\begin{aligned}
  t_1^*&=\min\left\{t\in[0,T]:\Gamma_i(t)\cap\Gamma_{i+1}(t)\cap\Omega\neq\varnothing\right\},\\
  t_2^*&=\max\left\{t\in[0,T]:\Gamma_i(t)\cap\Gamma_{i+1}(t)\cap\Omega\neq\varnothing\right\}.
\end{aligned}
  \label{eq:2d-entry-exit-times}
\end{equation}
Before the intersection, the parent interfaces separate the three state branches. With $\phi_i<0$ on the $u_{i-1}$ side and $\phi_{i+1}>0$ on the $u_{i+1}$ side, the uncollided sectors are
\begin{equation}
  u=u_{i-1}\ \text{if}\ \phi_i<0,\ \phi_{i+1}<0,
  \qquad
  u=u_i\ \text{if}\ \phi_i>0,\ \phi_{i+1}<0,
  \qquad
  u=u_{i+1}\ \text{if}\ \phi_i>0,\ \phi_{i+1}>0.
  \label{eq:2d-parent-states}
\end{equation}
For $t\in[t_1^*,t_2^*]$, the newly formed crossed wedge $\phi_i<0$, $\phi_{i+1}>0$ is
partitioned between the exterior states $u_{i-1}$ and $u_{i+1}$ by a new interaction
interface. For the two-dimensional Burgers configuration considered here, orient the new level set
so that $\phi<0$ contains the larger state and $\phi_x+\phi_y>0$. Then the interface obeys
\begin{equation}
  \phi_t+\frac{u^-+u^+}{2}(\phi_x+\phi_y)=0,
  \qquad u^-\geq u^+,
  \label{eq:2d-branch-interface}
\end{equation}
which combines the scalar Rankine--Hugoniot speed with the Burgers entropy condition for this orientation. For a general level-set orientation, compressivity is expressed by $(u^--u^+)(\phi_x+\phi_y)>0$ instead of $u^-\geq u^+$ alone. At $t=t_2^*$, the collided parent portions have left the interaction region and the outgoing interface between $u_{i-1}$ and $u_{i+1}$ remains active.

\subsection{Local topology reconstruction in one dimension}
\label{subsec:local-reconstruction}

Returning to the one-dimensional controller, let two active incoming FrontNets meet at $(x_*,t_*)$:
\begin{equation}
  \gamma_i(t_*)=\gamma_j(t_*)=x_*.
  \label{eq:interaction-point}
\end{equation}
The incoming configuration is evolved up to $t_*$. For a collision of
two discontinuities, the local Riemann data are the traces supplied by
the two exterior regional states at the event,
\begin{equation}
  \mathbf U_L=\lim_{x\to x_*^-}\mathbf U(x,t_*^-),
  \qquad
  \mathbf U_R=\lim_{x\to x_*^+}\mathbf U(x,t_*^-).
  \label{eq:interaction-exterior-traces}
\end{equation}
In local coordinates centered at the interaction,
\begin{equation}
  \tau=t-t_*,
  \qquad
  \xi=x-x_*.
  \label{eq:interaction-local-coordinates}
\end{equation}
the Riemann initial data are $\mathbf U_L$ for $\xi<0$ and $\mathbf U_R$
for $\xi>0$ at $\tau=0$. For an event involving a continuous characteristic
front, the post-event connectivity follows the corresponding transmission
or reflection rule. Both updates use the interface constraints of
Section~\ref{subsec:wave-representations}.

For every newly generated interface $\gamma_\ell^{\mathrm{new}}$, initialization at the interaction point is imposed by
\begin{equation}
  \gamma_\ell^{\mathrm{new}}(t)
  =x_*+(t-t_*)NN_{\theta,\ell}^{\mathrm{front}}(t),
  \qquad
  \gamma_\ell^{\mathrm{new}}(t_*)=x_*.
  \label{eq:new-front-initialization}
\end{equation}
In particular, when an outgoing rarefaction is born,
\begin{equation}
  \gamma_i^{(0)}(t_*)=\gamma_i^{(1)}(t_*)=x_*,
  \label{eq:rarefaction-birth-initialization}
\end{equation}
after which the two boundaries separate under their respective characteristic-speed constraints.

\subsubsection{Collision of two discontinuous interfaces}

The middle RegionNet in the incoming three-region configuration loses
its spatial support at $t_*$ and is removed. The solver uses the
admissible local Riemann solution for $(\mathbf U_L,\mathbf U_R)$ to
assign the outgoing wave families and types. The nonzero waves
determine the active interfaces and their ordering. A shock or contact
requires one FrontNet, and a rarefaction requires two FrontNets and a
fan region. For scalar Burgers, $u_L>u_R$ gives a shock, $u_L<u_R$ gives
a rarefaction, and equality yields a constant local state.

\subsubsection{Interaction involving a continuous characteristic interface}

For each supported event involving a continuous characteristic front,
the controller takes an event-specific continuation rule as input.
The rule specifies the characteristic family, propagation side, and
adjacent regions for each continued branch. While a transmitted branch
continues across the encountered interface, a reflected branch remains
on the incident side, with unaffected interfaces and regional data retained.
Each continued characteristic branch uses a common
state trace and the corresponding characteristic speed. Any continuing
shock or contact remains subject to its own interface conditions.

For a fan cut by a shock or contact, one possible update uses two
subfan FanNets. One is bounded by the continued discontinuity and the
outgoing characteristic interface. The other is bounded by the
continued discontinuity and the unaffected fan boundary. Let $i$ label the incoming fan and let $j=0,1$ index its left and right subfans, respectively. These local subfan indices are distinct from the global regional indices after reconstruction. Write $\delta_i(t)$ for the continued discontinuity, with $\gamma_i^{(0)}(t)<\delta_i(t)<\gamma_i^{(1)}(t)$. Each subfan has its own FanNet correction and an independent one-sided TraceNet at $\delta_i$:
\begin{center}
\small
\begin{tabular}{cllll}
\hline
$j$ & Subfan state & Correction network & TraceNet value & Characteristic boundary\\
\hline
0 & $\mathbf U_i^0$ & $NN_{\theta_i^0}$ & $\mathbf v_i^0$ (left trace) & $\gamma_i^{(0)}$\\
1 & $\mathbf U_i^1$ & $NN_{\theta_i^1}$ & $\mathbf v_i^1$ (right trace) & $\gamma_i^{(1)}$\\
\hline
\end{tabular}
\end{center}
Thus $\mathbf v_i^0$ and $\mathbf v_i^1$ are the limits of the corresponding subfan states as $x\to\delta_i(t)^-$ and $x\to\delta_i(t)^+$, respectively. The continuing shock or contact couples these traces through its interface conditions. Let $\ell_j(i)$ be the global index, in the reconstructed topology, of the exterior region adjoining characteristic boundary $\gamma_i^{(j)}$. Its regional network $\mathbf U_{\ell_j(i)}$ supplies the exterior endpoint trace of subfan $j$. In subfan $j$, set
\[
 \xi=\frac{x-\delta_i(t)}{\gamma_i^{(j)}(t)-\delta_i(t)},
\]
so that $\xi=0$ is the discontinuity and $\xi=1$ the characteristic boundary.
The endpoint-matched representation is
\begin{equation}
\begin{aligned}
  \mathbf U_i^{j}(x,t)=\mathbf v_i^j(t)(1-\xi)
  +\mathbf U_{\ell_j(i)}(\gamma_i^{(j)}(t),t)\xi+\xi(1-\xi)NN_{\theta_i^j}(\xi,t),\qquad j=0,1.
\end{aligned}
  \label{eq:interaction-fan-representation}
\end{equation}

The initial data for the new or reconnected networks come from the
retained regional fields and their traces. The regional PDE residual
and the interface constraints then couple their subsequent evolution.

\subsection{Topology-update procedure}
\label{subsec:topology-procedure}

\begin{figure}[t]
  \centering
  \includegraphics[width=0.95\linewidth]{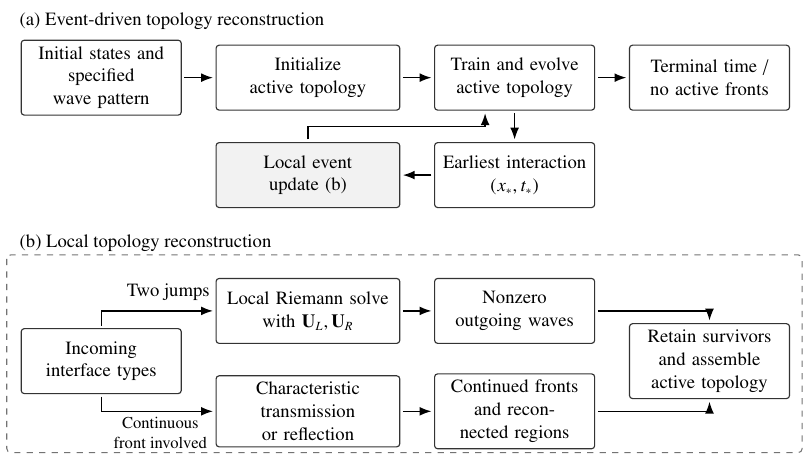}
  \caption{Event-driven topology reconstruction for discontinuity collisions and continuous-front encounters.}
  \label{fig:event-driven-reconstruction}
  \label{fig:outgoing-wave-reidentification}
  \label{fig:singularity-driven-cycle}
\end{figure}

Algorithm~\ref{alg:outgoing-wave-reidentification} takes a selected pairwise interaction from the event detector and implements the local reconstruction in Section~\ref{subsec:local-reconstruction}. It combines newly generated networks with uncollided branches before resuming training; the chronological event loop is shown in Figure~\ref{fig:event-driven-reconstruction}(a).

\begin{algorithm}[t]
  \caption{Event-driven topology reconstruction for a one-dimensional pairwise interaction}
  \label{alg:outgoing-wave-reidentification}
  \begin{algorithmic}[1]
    \Require event $(x_*,t_*)$, incoming interfaces $\gamma_i,\gamma_j$ and their types, incoming networks, governing PDE, and the continuation rule for a continuous-front event
    \Ensure outgoing wave configuration $\mathcal W_{\mathrm{out}}$, active FrontNets $\mathcal F_{\mathrm{act}}$, and active RegionNets $\mathcal N_{\mathrm{act}}$
    \If{both incoming interfaces carry jumps}
      \State Solve the local Riemann problem with exterior traces $(\mathbf U_L,\mathbf U_R)$ from \eqref{eq:interaction-exterior-traces}.
      \State Form $\mathcal W_{\mathrm{out}}$ from the nonzero outgoing waves.
    \Else
      \State Form $\mathcal W_{\mathrm{out}}$ using the event's transmission or reflection rule.
    \EndIf
    \State Retain surviving networks and fan data in $\mathcal B_{\mathrm{surv}}$.
    \State Remove terminated interface segments and regions whose support vanishes.
    \State Construct $\mathcal F_{\mathrm{new}}$ and $\mathcal N_{\mathrm{new}}$ for the new branches and regions.
    \State Initialize new interfaces using \eqref{eq:new-front-initialization}; apply \eqref{eq:rarefaction-birth-initialization} to newly generated rarefactions.
    \State Initialize any event-activated trace network from the trained incoming field; couple new regions to the retained states and traces.
    \State Assemble $(\mathcal F_{\mathrm{act}},\mathcal N_{\mathrm{act}})$ from $(\mathcal F_{\mathrm{new}},\mathcal N_{\mathrm{new}})$ and $\mathcal B_{\mathrm{surv}}$.
    \State Impose the wave-specific interface constraints and couple the new regions to surviving branches.
    \State Resume training of the assembled active topology for $t>t_*$.
    \State \Return $(\mathcal W_{\mathrm{out}},\mathcal F_{\mathrm{act}},\mathcal N_{\mathrm{act}})$.
  \end{algorithmic}
\end{algorithm}

The global controller repeats the reconstruction chronologically until the terminal time is reached or all active interfaces have exited the domain.

% ============================================================

\section{Numerical Experiments}
\label{sec:experiments}

We evaluate the proposed wave-family-aware (WFA) framework on one- and two-dimensional scalar conservation laws, shallow-water and Euler systems, and a coplanar MHD shock tube. All computations and diagnostics are carried out in double precision (\texttt{float64}) on a workstation with an Intel Core Ultra 7 265KF CPU (32\,GiB RAM) and an NVIDIA GeForce RTX 5070 Ti GPU (16\,GB) using PyTorch; complete software versions, network architectures, and collocation settings are detailed in \ref{app:elm}.

Unless stated otherwise, each ELM backbone uses a single hidden layer of 32 fixed $\tanh$ features with an affine readout updated by damped Gauss--Newton optimization (\ref{app:elm}). To isolate the roles of explicit interface tracking and endpoint-matched rarefaction fans, the four-mode ablations compare four variants under a 30\,s GPU budget: \emph{Full} (explicit shocks, contacts, and endpoint-matched FanNets), \emph{Plain fan} (explicit fan boundaries with soft continuity penalties), \emph{Shock-only} (or \emph{Contact + shock} for Euler, which tracks only jump discontinuities and thus mirrors discontinuity-only front-tracking paradigms such as~\cite{LorinNovruzi2024} within the same ELM+GN backbone), and the \emph{Global ELM+GN baseline} without explicit interfaces. For selected benchmarks, we compare against serial CPU finite-volume WENO5-Z~\cite{BorgesCarmonaCostaDon2008} with third-order SSP Runge--Kutta stepping~\cite{GottliebShuTadmor2001} (using Godunov, HLLE~\cite{Einfeldt1988}, and HLLC~\cite{ToroSpruceSpeares1994} fluxes for scalar, shallow-water, and Euler problems, respectively), with finite-volume grids giving CPU runtimes of approximately 30\,s. Unless noted as single-seed runs, all neural tables report arithmetic means and sample standard deviations (in parentheses) over seeds 1234, 2345, and 3456, across-seed histories average linearly interpolated diagnostics on the common time interval, and plotted neural solutions display seed 1234. Dashes denote unavailable diagnostics, and absolute event errors are computed from unrounded coordinates prior to averaging.

For a scalar field $v$ on a diagnostic grid $\mathcal G=\{z_n\}_{n=1}^{M}$, we use the normalized discrete norm
\begin{equation}
  \|v\|_{\ell^q(\mathcal G)}
  :=\left(\frac{1}{M}\sum_{n=1}^{M}|v(z_n)|^q\right)^{1/q},
  \qquad q\in\{1,2\},
  \label{eq:discrete-field-norm}
\end{equation}
and evaluate relative $L^q$ errors componentwise as $\|U_\theta-U_{\mathrm{ref}}\|_{\ell^q(\mathcal G)}/\|U_{\mathrm{ref}}\|_{\ell^q(\mathcal G)}$. For a one-dimensional interface compared at $M$ common active time samples, we report $\mathrm{RMSE}_\gamma=\bigl[M^{-1}\sum_{m=1}^{M}|\gamma_\theta(t_m)-\gamma_{\mathrm{ref}}(t_m)|^2\bigr]^{1/2}$. An explicitly subscripted vector norm $\|\cdot\|_2$ denotes the pointwise Euclidean norm. The empirical mean-square training residual and masked interface norm are summarized in \ref{app:elm}, and the two-dimensional approximate normal-distance metric is introduced in Section~\ref{subsec:exp-2d-burgers}.

\subsection{One-dimensional Burgers problems}
In 3-state and 5-state Burgers experiments, all field errors are evaluated on a common
$200\times200$ grid. The full and plain-fan variants use all shocks and rarefaction fans;
the latter removes the fan endpoint-linear construction. The shock-only variant uses only
shock interfaces, and the global ELM+GN baseline has no explicit interface. Each ELM+GN mode has a 30\,s target.

\begin{example}[Three-state Burgers shock--rarefaction problem]

The inviscid Burgers equation is
\begin{equation}
  \frac{\partial u}{\partial t}+\frac{\partial}{\partial x}\left(\frac{u^2}{2}\right)=0,\quad (x,t)\in(0,3)\times(0,1),
  \label{eq:exp-burgers-three-state}
\end{equation}
\begin{equation}
  u(x,0)=
  \begin{cases}
    0, & 0<x<1,\\
    2, & 1<x<2,\\
    -4, & 2<x<3.
  \end{cases}
  \label{eq:exp-burgers-three-state-ic}
\end{equation}

% The shock trajectory and exact entropy solution used for evaluation are
% \begin{equation}
% \begin{gathered}
%   \gamma_S^{\mathrm{ex}}(t)=
%   \begin{cases}
%     2-t, & 0\leq t\leq\tfrac13,\\
%     1-4t+2\sqrt{3t}, & \tfrac13<t\leq\tfrac34,\\
%     \tfrac52-2t, & \tfrac34<t\leq1.
%   \end{cases}
%   \qquad
%   u_{\mathrm{ex}}(x,t)=
%   \begin{cases}
%     \min\!\left\{2,\max\!\left\{0,\frac{x-1}{t}\right\}\right\},
%       & x<\gamma_S^{\mathrm{ex}}(t),\\[2pt]
%     -4, & x\geq\gamma_S^{\mathrm{ex}}(t).
%   \end{cases}
% \end{gathered}
%   \label{eq:exp-burgers-three-state-exact-field}
% \end{equation}

The finite-volume comparison uses 7262 cells.
Figures~\ref{fig:burgers_three_state_fields} and \ref{fig:burgers_three_state}
show the fields and interface trajectories. Table~\ref{tab:exp-burgers-three-state-error}
compares field and interface errors for the ablations and WENO5-Z and reports
field errors for additional neural baselines. The WFA variants with trainable
multilayer perceptrons (MLPs) retain the interface topology and physical
constraints. The scalar wPINN adaptation uses a weak Kru\v{z}kov entropy
residual~\cite{DeRyck2024}. \ref{subsec:external-baseline-configs} gives the
training configurations and measured timing ranges for the additional neural
baselines. Table~\ref{tab:exp-burgers-three-state-events} gives the event
coordinates and absolute errors.

\begin{figure}[htbp]
  \centering
  \includegraphics[width=1\linewidth]{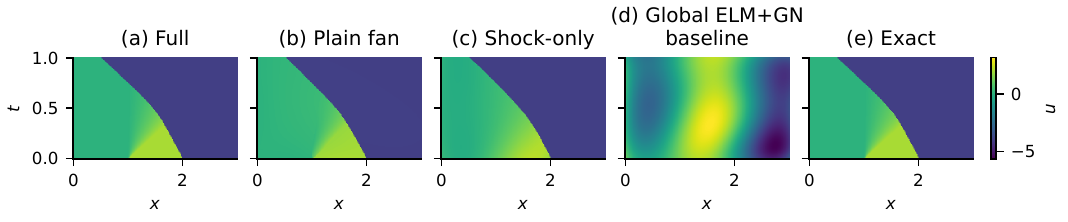}
  \caption{Three-state Burgers fields for the four neural modes and the analytical entropy solution.}
  \label{fig:burgers_three_state_fields}
\end{figure}

\begin{figure}[htbp]
  \centering
  \includegraphics[width=1\linewidth]{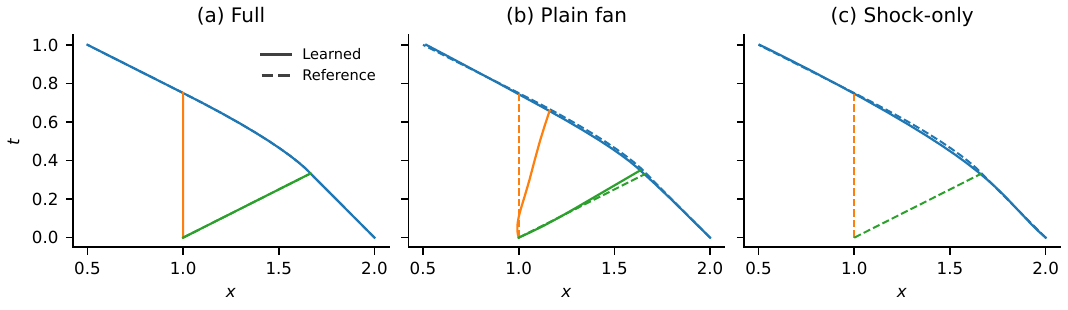}
  \caption{Learned and analytical interface trajectories for the three-state Burgers problem.}
  \label{fig:burgers_three_state}
\end{figure}

\begin{table}[htbp]
  \centering\small
  \renewcommand{\arraystretch}{1.12}
  \setlength{\tabcolsep}{4pt}
  \caption{Field errors, interface RMSEs, and wall times for the three-state Burgers problem.}
  \label{tab:exp-burgers-three-state-error}
  \resizebox{0.98\linewidth}{!}{%
  \begin{tabular}{@{}lrrrrrr@{}}
    \hline
    Method & Relative $L^1(u)$ & Relative $L^2(u)$ & \shortstack{Shock\\RMSE}
    & \shortstack{Fan $j=0$\\RMSE} & \shortstack{Fan $j=1$\\RMSE} & \shortstack{Wall time\\(s)}\\
    \hline
    \multicolumn{7}{@{}l}{\textit{Ablations and finite-volume comparison}}\\
    WFA + ELM+GN (Full) & \seedstat{1.603\times10^{-5}}{9.127\times10^{-7}} & \seedstat{1.855\times10^{-5}}{1.047\times10^{-6}} & \seedstat{2.476\times10^{-5}}{4.498\times10^{-6}} & \seedstat{6.473\times10^{-6}}{4.580\times10^{-7}} & \seedstat{<10^{-13}}{<10^{-13}} & \seedstat{30.08}{0.05}\\
    Plain fan & \seedstat{3.172\times10^{-2}}{2.976\times10^{-3}} & \seedstat{1.065\times10^{-1}}{5.392\times10^{-3}} & \seedstat{1.442\times10^{-2}}{1.062\times10^{-3}} & \seedstat{9.111\times10^{-2}}{8.717\times10^{-3}} & \seedstat{2.608\times10^{-2}}{2.115\times10^{-3}} & \seedstat{30.05}{0.05}\\
    Shock-only & \seedstat{3.734\times10^{-2}}{4.951\times10^{-3}} & \seedstat{1.027\times10^{-1}}{6.516\times10^{-3}} & \seedstat{1.272\times10^{-2}}{2.075\times10^{-3}} & -- & -- & \seedstat{30.03}{0.01}\\
    Global ELM+GN (32 features) & \seedstat{6.491\times10^{-1}}{2.958\times10^{-1}} & \seedstat{6.598\times10^{-1}}{3.164\times10^{-1}} & -- & -- & -- & \seedstat{30.01}{0.01}\\
    WENO5-Z & \(7.726\times10^{-4}\) & \(2.399\times10^{-2}\) & -- & -- & -- & 28.15\\
    \hline
    \multicolumn{7}{@{}l}{\textit{Additional neural baselines}}\\
    WFA + MLP (Adam) & \seedstat{1.311\times10^{-2}}{2.067\times10^{-3}} & \seedstat{7.989\times10^{-2}}{7.089\times10^{-3}} & \seedstat{1.183\times10^{-2}}{1.820\times10^{-3}} & \seedstat{1.714\times10^{-3}}{4.146\times10^{-4}} & \seedstat{1.585\times10^{-5}}{1.294\times10^{-5}} & \seedstat{30.04}{0.01}\\
    WFA + MLP (Adam/L-BFGS) & \seedstat{1.323\times10^{-3}}{5.784\times10^{-4}} & \seedstat{3.397\times10^{-2}}{4.592\times10^{-3}} & \seedstat{9.667\times10^{-4}}{3.219\times10^{-4}} & \seedstat{1.233\times10^{-3}}{8.361\times10^{-4}} & \seedstat{6.619\times10^{-6}}{5.546\times10^{-6}} & \seedstat{30.13}{0.04}\\
    Global ELM+GN (256 features) & \seedstat{3.378\times10^{-1}}{1.969\times10^{-2}} & \seedstat{3.811\times10^{-1}}{1.641\times10^{-2}} & -- & -- & -- & \seedstat{30.04}{0.01}\\
    Fixed-partition ELM+GN & \seedstat{4.684\times10^{-1}}{9.736\times10^{-2}} & \seedstat{6.035\times10^{-1}}{9.035\times10^{-2}} & -- & -- & -- & \seedstat{30.33}{0.20}\\
    wPINN adaptation & \seedstat{2.053\times10^{-1}}{5.360\times10^{-2}} & \seedstat{2.803\times10^{-1}}{4.586\times10^{-2}} & -- & -- & -- & \seedstat{30.03}{0.01}\\
    wPINN adaptation & \(1.785\times10^{-1}\) & \(2.321\times10^{-1}\) & -- & -- & -- & 300.00\\
    \hline
  \end{tabular}%
  }
  \par\smallskip
  \begin{minipage}{0.98\linewidth}
  \footnotesize
  Wall times are measured during GPU training for neural methods and CPU evolution for WENO5-Z. The 300\,s wPINN result uses seed 1234.
  \end{minipage}
\end{table}

\begin{table}[htbp]
  \centering\small\renewcommand{\arraystretch}{1.15}
  \caption{Predicted and exact event coordinates and their absolute errors for the three-state Burgers problem.}
  \label{tab:exp-burgers-three-state-events}
  \resizebox{0.98\linewidth}{!}{%
  \begin{tabular}{lrrrrrr}
    \hline
    Event & $t_{\rm pred}$ & $t_{\rm exact}$ & $|\Delta t|$ & $x_{\rm pred}$ & $x_{\rm exact}$ & $|\Delta x|$\\
    \hline
    Fan boundary $j=1$--shock & \seedstat{0.333333333}{0.000000000} & 0.333333333 & \seedstat{<10^{-13}}{0} & \seedstat{1.666666667}{0.000000000} & 1.666666667 & \seedstat{<10^{-13}}{0}\\
    Shock--fan boundary $j=0$ & \seedstat{0.750006093}{0.000003880} & 0.750000000 & \seedstat{6.093\times10^{-6}}{3.880\times10^{-6}} & \seedstat{1.000018434}{0.000000750} & 1.000000000 & \seedstat{1.843\times10^{-5}}{7.496\times10^{-7}}\\
    \hline
  \end{tabular}%
  }
\end{table}

\end{example}

\begin{example}[Five-state configuration with shock merger]
The governing equation is again \eqref{eq:exp-burgers-three-state} with
\begin{equation}
  u(x,0)=
  \begin{cases}
    2, & -1<x<-0.6,\\
    0, & -0.6<x<-0.2,\\
    1, & -0.2<x<0.15,\\
    0.2, & 0.15<x<0.45,\\
    1.2, & 0.45<x<1.55.
  \end{cases}
  \label{eq:exp-burgers-five-state-ic}
\end{equation}

% \begin{equation}
%   t_m=\left[\frac{65}{89}
%     \left(\sqrt{\frac25}+\frac{13\sqrt2}{20}\right)\right]^2,
%   \qquad x_m=\frac18+\frac{41}{65}t_m.
%   \label{eq:exp-burgers-five-exact-merge}
% \end{equation}
% \begin{equation}
% \begin{aligned}
%   \gamma_0^{\mathrm{ex}}(t)&=
%   \begin{cases}
%     -\frac35+t, & 0\leq t\leq\frac25,\\
%     -\frac15+2t-2\sqrt{\frac{2t}{5}}, & \frac25<t\leq t_m,
%   \end{cases}
%   &\quad
%   \gamma_1^{\mathrm{ex}}(t)&=
%   \begin{cases}
%     \frac3{20}+\frac35t, & 0\leq t\leq\frac34,\\
%     \frac9{20}+t-\frac25\sqrt{3t}, & \frac34<t\leq\frac{169}{192},\\
%     \frac18+\frac{41}{65}t, & \frac{169}{192}<t\leq t_m.
%   \end{cases}
% \end{aligned}
%   \label{eq:exp-burgers-five-exact-parents}
% \end{equation}
% \begin{equation}
%   f_0(x,t)=\min\!\left\{1,\max\!\left\{0,\frac{x+1/5}{t}\right\}\right\},
%   \qquad
%   f_1(x,t)=\min\!\left\{\frac65,\max\!\left\{\frac15,\frac{x-9/20}{t}\right\}\right\}.
%   \label{eq:exp-burgers-five-exact-fans}
% \end{equation}
% \begin{equation}
% \begin{aligned}
%   s(t)&=
%   \begin{cases}
%     \gamma_0^{\mathrm{ex}}(t), & 0<t<t_m,\\
%     \frac9{20}+2t+\left(x_m-\frac9{20}-2t_m\right)\sqrt{\frac{t}{t_m}},
%        & t_m\leq t\leq\frac32,
%   \end{cases}\\[2pt]
%   u_{\mathrm{ex}}(x,t)&=
%   \begin{cases}
%     2, & x<s(t),\\
%     f_0(x,t), & 0<t<t_m,\quad
%        \gamma_0^{\mathrm{ex}}(t)\leq x<\gamma_1^{\mathrm{ex}}(t),\\
%     f_1(x,t), & \text{otherwise},
%   \end{cases}
%   \qquad 0<t\leq\frac32.
% \end{aligned}
%   \label{eq:exp-burgers-five-exact-field}
% \end{equation}

The analytical entropy solution provides the field reference over
$-1<x<1.55$, $0\leq t\leq1.5$. The computed solutions are evaluated on the same
$200\times200$ grid for all four modes.

The finite-volume comparison uses 7752 cells.
Figures~\ref{fig:burgers_five_state} and \ref{fig:burgers_five_state_fields}
show the trajectories and selected profiles. Tables~\ref{tab:exp-burgers-five-state-error} and \ref{tab:exp-burgers-five-state-events} give the field, interface, and event errors.

\begin{figure}[htbp]
  \centering
  \includegraphics[width=1\linewidth]{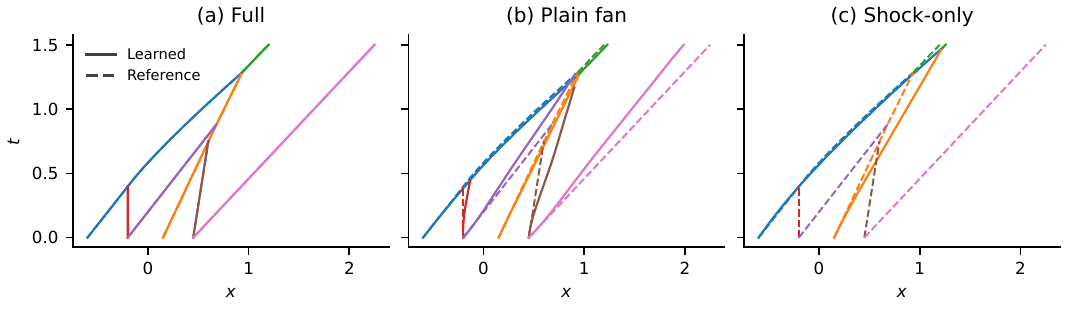}
  \caption{Learned and analytical interface trajectories for the five-state Burgers problem.}
  \label{fig:burgers_five_state}
\end{figure}

\begin{figure}[htbp]
  \centering
  \includegraphics[width=1\linewidth]{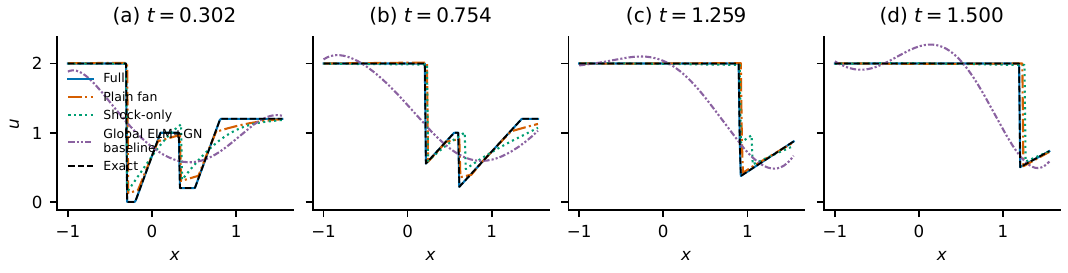}
  \caption{Five-state Burgers profiles for the four neural modes and the analytical entropy solution at four selected times.}
  \label{fig:burgers_five_state_fields}
\end{figure}

\begin{table}[htbp]
  \centering\small\renewcommand{\arraystretch}{1.15}
  \caption{Field and interface errors and wall times for the five-state Burgers problem.}
  \label{tab:exp-burgers-five-state-error}
  \resizebox{0.98\linewidth}{!}{%
  \begin{tabular}{lrrrrr}
    \hline
    Metric & Full & Plain fan & Shock-only & \shortstack{Global ELM+GN\\baseline} & WENO5-Z\\
    \hline
    Relative $L^1(u)$ & \seedstat{1.620\times10^{-4}}{5.140\times10^{-5}} & \seedstat{2.610\times10^{-2}}{3.337\times10^{-3}} & \seedstat{5.203\times10^{-2}}{7.149\times10^{-3}} & \seedstat{1.915\times10^{-1}}{4.793\times10^{-3}} & \(1.323\times10^{-4}\)\\
    Relative $L^2(u)$ & \seedstat{7.701\times10^{-3}}{9.821\times10^{-4}} & \seedstat{8.834\times10^{-2}}{9.496\times10^{-3}} & \seedstat{1.043\times10^{-1}}{1.888\times10^{-2}} & \seedstat{2.384\times10^{-1}}{1.438\times10^{-2}} & \(4.874\times10^{-3}\)\\
    Shock 0 RMSE & \seedstat{1.495\times10^{-4}}{4.950\times10^{-5}} & \seedstat{1.756\times10^{-2}}{4.957\times10^{-3}} & \seedstat{9.744\times10^{-3}}{4.785\times10^{-3}} & -- & --\\
    Shock 1 RMSE & \seedstat{1.566\times10^{-5}}{5.821\times10^{-6}} & \seedstat{1.407\times10^{-2}}{4.655\times10^{-3}} & \seedstat{5.727\times10^{-2}}{3.542\times10^{-2}} & -- & --\\
    Merged shock RMSE & \seedstat{2.683\times10^{-4}}{8.752\times10^{-5}} & \seedstat{2.572\times10^{-2}}{5.143\times10^{-3}} & \seedstat{3.166\times10^{-2}}{2.445\times10^{-2}} & -- & --\\
    Fan 0 boundary $j=0$ RMSE & \seedstat{5.438\times10^{-5}}{3.663\times10^{-5}} & \seedstat{2.017\times10^{-2}}{4.755\times10^{-3}} & -- & -- & --\\
    Fan 0 boundary $j=1$ RMSE & \seedstat{3.267\times10^{-5}}{2.391\times10^{-5}} & \seedstat{5.062\times10^{-2}}{7.465\times10^{-3}} & -- & -- & --\\
    Fan 1 boundary $j=0$ RMSE & \seedstat{1.233\times10^{-5}}{8.074\times10^{-6}} & \seedstat{6.248\times10^{-2}}{1.266\times10^{-2}} & -- & -- & --\\
    Fan 1 boundary $j=1$ RMSE & \seedstat{3.086\times10^{-6}}{7.681\times10^{-7}} & \seedstat{1.406\times10^{-1}}{1.832\times10^{-2}} & -- & -- & --\\
    Wall time (s) & \seedstat{32.02}{0.18} & \seedstat{30.78}{0.61} & \seedstat{30.05}{0.04} & \seedstat{30.01}{0.01} & 27.26\\
    \hline
  \end{tabular}%
  }
\end{table}

\begin{table}[htbp]
  \centering\small\renewcommand{\arraystretch}{1.15}
  \caption{Predicted and exact event times and their absolute errors for the five-state Burgers problem.}
  \label{tab:exp-burgers-five-state-events}
  \begin{tabular}{lrrr}
    \hline
    Event & $t_{\rm pred}$ & $t_{\rm exact}$ & $|\Delta t|$\\
    \hline
    Shock 0 enters fan 0 & \seedstat{0.400000000}{0.000000000} & 0.400000000 & \seedstat{<10^{-13}}{<10^{-13}}\\
    Shock 1 enters fan 1 & \seedstat{0.750037820}{0.000114118} & 0.750000000 & \seedstat{8.055\times10^{-5}}{7.372\times10^{-5}}\\
    Fan 0 boundary $j=1$ reaches shock 1 & \seedstat{0.880248991}{0.000127900} & 0.880208333 & \seedstat{8.470\times10^{-5}}{8.987\times10^{-5}}\\
    Shock merger & \seedstat{1.284601681}{0.000136377} & 1.284278039 & \seedstat{3.236\times10^{-4}}{1.364\times10^{-4}}\\
    \hline
  \end{tabular}
\end{table}

\end{example}

\begin{figure}[t]
  \centering
  \includegraphics[width=0.98\linewidth]{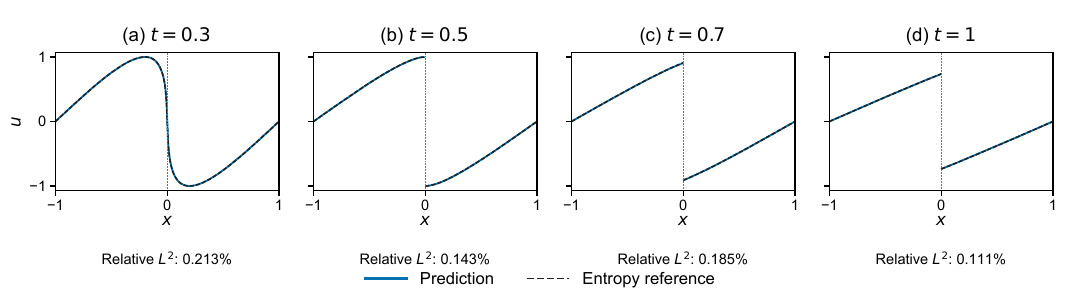}
  \caption{Predicted and analytical Burgers profiles at four times for sinusoidal initial data.}
  \label{fig:burgers_sine_birth}
\end{figure}

\begin{figure}[t]
  \centering
  \includegraphics[width=\linewidth]{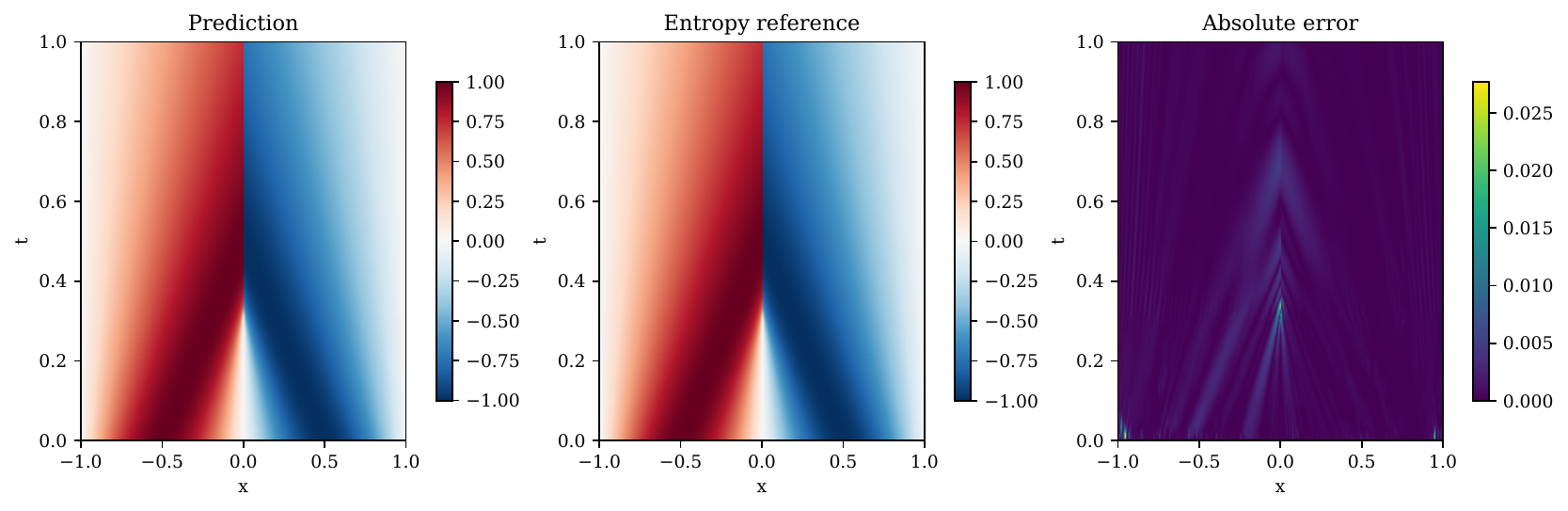}
  \caption{Predicted, analytical, and absolute-error fields for the two-stage Burgers solution with sinusoidal initial data.}
  \label{fig:burgers-sine-two-stage-field}
\end{figure}

\begin{example}[Sine-wave initial data with shock birth]
The governing equation is \eqref{eq:exp-burgers-three-state} on $(x,t)\in(-1,1)\times(0,1)$ with smooth initial and boundary data
\begin{equation}
  u(x,0)=-\sin(\pi x),
  \qquad u(-1,t)=u(1,t)=0,
  \label{eq:exp-burgers-sine-ic}
\end{equation}
whose analytical entropy solution forms a shock at $(x_b,t_b)=(0,1/\pi)$ that remains stationary at $x_s(t)=0$. Results are reported for seed 1234. Because smooth pre-shock steepening exhibits globally varying nonlinear gradients, we employ richer fixed spatial--temporal bases (combining $\tanh$, Fourier~\cite[Chapter~2]{ShenTangWang2011}, and Chebyshev time functions) in a two-stage damped Gauss--Newton procedure; basis counts, residual weights, and adaptive collocation enrichment schedules are detailed in \ref{subsec:ablation-configurations}.

In the pre-birth stage on $[0,0.3]$ (303.55\,s), the smooth field and auxiliary characteristic map are jointly trained with initial conditions enforced structurally; scanning the Jacobian collapse beyond the training window yields the birth estimate in Table~\ref{tab:exp-burgers-sine-birth}. Restarting from the frozen slice at $t=0.3$, the post-birth stage jointly optimizes the two regional fields and the learned shock front over $[0.3,1]$ (302.79\,s). Figures~\ref{fig:burgers_sine_birth} and \ref{fig:burgers-sine-two-stage-field} show selected profiles and the assembled field, while Table~\ref{tab:exp-burgers-sine-error} summarizes the field and shock-position errors.
\end{example}

\begin{table}[htbp]
  \centering\small
  \caption{Field, slice, and shock-position errors for Burgers with sinusoidal initial data.}
  \label{tab:exp-burgers-sine-error}
  \begin{tabular}{llr}
    \hline
    Metric & Evaluation interval / grid & Value\\
    \hline
    Pre-stage relative $L^2$ & $[0,0.3]$ / $500\times80$ & $1.709\times10^{-3}$\\
    Restart relative $L^2$ & $[0.3,1]$ / $400\times200$ & $1.545\times10^{-3}$\\
    Assembled relative $L^2$ & $[0,1]$ / $400\times200$ & $1.608\times10^{-3}$\\
    Slice relative $L^2$, $t=0.3$ & 400 points & $2.133\times10^{-3}$\\
    Slice relative $L^2$, $t=0.5$ & 400 points & $1.431\times10^{-3}$\\
    Slice relative $L^2$, $t=0.7$ & 400 points & $1.853\times10^{-3}$\\
    Slice relative $L^2$, $t=1$ & 400 points & $1.109\times10^{-3}$\\
    Shock MAE & $[1/\pi,1]$ / 10001 times & $6.046\times10^{-4}$\\
    Shock RMSE & $[1/\pi,1]$ / 10001 times & $7.738\times10^{-4}$\\
    \hline
  \end{tabular}
\end{table}

\begin{table}[htbp]
  \centering\small
  \caption{Predicted and exact shock-birth coordinates and their absolute errors for Burgers with sinusoidal initial data.}
  \label{tab:exp-burgers-sine-birth}
  \begin{tabular}{lrrr}
    \hline
    Quantity & Prediction & Exact reference & Absolute error\\
    \hline
    Birth time $\widehat t_b$ & $0.32082604$ & $0.31830989$ & $2.516\times10^{-3}$\\
    Birth location $\widehat x_b$ & $5.347\times10^{-5}$ & $0$ & $5.347\times10^{-5}$\\
    \hline
  \end{tabular}
\end{table}

\subsection{Two-dimensional scalar Burgers problems}
\label{subsec:exp-2d-burgers}

The following tests assess level-set branching during a shock--shock interaction and compare two coordinate constructions for a curved rarefaction fan.

For a two-dimensional interface branch $\Gamma_k$, let
$\{(\mathbf x_{k,m}^{\mathrm{ref}},t_{k,m})\}_{m=1}^{M_k}$
be samples on its active reference segments, and let
$\phi_{\theta,k}(\mathbf x,t)=0$ represent the corresponding learned branch.
We report the approximate normal-distance RMSE, obtained by first-order linearization,
\begin{equation}
\begin{aligned}
  d_{k,m}^{\mathrm{lin}}&
  =\frac{\phi_{\theta,k}(\mathbf x_{k,m}^{\mathrm{ref}},t_{k,m})}
  {\sqrt{\left|\nabla_{\mathbf x}\phi_{\theta,k}
  (\mathbf x_{k,m}^{\mathrm{ref}},t_{k,m})\right|^2+\varepsilon_d}},\\
  \mathrm{RMSE}_{\Gamma_k}&
  =\left(\frac{1}{M_k}\sum_{m=1}^{M_k}
  |d_{k,m}^{\mathrm{lin}}|^2\right)^{1/2},
  \quad \varepsilon_d=10^{-12}.
\end{aligned}
  \label{eq:2d-interface-normal-rmse}
\end{equation}
The gradient is evaluated by automatic differentiation at fixed time.
The resulting displacement is a first-order approximation along the
local normal to the learned zero level set. It is valid near a regular
point when the displacement is small relative to the local geometric
variation and $\varepsilon_d\ll|\nabla_{\mathbf x}\phi_{\theta,k}|^2$.

\begin{example}[Three-state interface branching]

On $(x,y)\in[0,3]^2$, the governing equation is
\begin{equation}
  \frac{\partial u}{\partial t}+\frac{\partial}{\partial x}\left(\frac{u^2}{2}\right)+\frac{\partial}{\partial y}\left(\frac{u^2}{2}\right)=0,
  \label{eq:exp-2d-burgers-branching}
\end{equation}
For a unit normal $n=(n_x,n_y)$, the associated normal characteristic speed is $\lambda_n(u)=\mathbf c(u)\cdot n=u(n_x+n_y)$. The initial data are
\begin{equation}
  u(x,y,0)=
  \begin{cases}
    2, & x+y<1,\\
    1, & x+y\geq1,\quad x+2y<5,\\
    0, & x+2y\geq5.
  \end{cases}
  \label{eq:exp-2d-burgers-branching-ic}
\end{equation}
The corresponding signed parent-level-set initializers are $\phi_{21}(x,y,0)=(x+y-1)/\sqrt2$ and $\phi_{10}(x,y,0)=(x+2y-5)/\sqrt5$, consistent with \eqref{eq:exp-2d-burgers-branching-ic}.

The computation covers $[0,3]^2\times[0,2]$. Each regional,
parent-interface, and outgoing-interface network uses 32 fixed
$\tanh$ features in a single hidden layer, with the readout
optimized by damped Gauss--Newton. The three runs stop at the damping
limit after 52.1--85.3\,s.
The space--time and final-time diagnostics use $200^3$ and $200^2$
grids, respectively, with the final slice at $T=2$.

Figure~\ref{fig:burgers_2d_branching_fields} compares the neural field with the exact field and
absolute error at the selected times. We locate the entry and exit of the
parent-interface intersection by refining changes in
membership of the physical box $[0,3]^2$ with up to 48 bisections.
Each common root used in the refinement satisfies
$\|(\phi_{21},\phi_{10})\|_2<5\times10^{-3}$.
Table~\ref{tab:exp-2d-branching-error} lists the field and interface errors.
Table~\ref{tab:exp-2d-branching-events} gives the intersection coordinates and
absolute errors, which are at the scale of double-precision roundoff for this
affine-interface benchmark.
The approximate normal-distance RMSE in \eqref{eq:2d-interface-normal-rmse} is computed separately for each run before taking the three-seed mean and sample standard deviation. The $10^{-14}$--$10^{-16}$ errors for this piecewise-constant, affine-interface benchmark are at the scale of double-precision roundoff in the sampled diagnostics.
% For \eqref{eq:2d-interface-normal-rmse}, reference samples are generated from
% 81 uniformly spaced times in $[0,2]$ and 181 uniformly spaced $x$ coordinates
% in $[0,3]$. The corresponding $y$ coordinates and active-sector restrictions are
% \begin{equation}
% \begin{aligned}
%   \Gamma_{21}^{\mathrm{ref}}:&\quad y=1+3t-x,
%        &&\psi_{10}<0,\\
%   \Gamma_{10}^{\mathrm{ref}}:&\quad y=\tfrac12(5+1.5t-x),
%        &&\psi_{21}>0,\\
%   \Gamma_{20}^{\mathrm{ref}}:&\quad y=\tfrac17(13+12t-5x),
%        &&\psi_{21}<0,\quad\psi_{10}>0,
% \end{aligned}
% \label{eq:branching-reference-rmse-samples}
% \end{equation}
% where $\psi_{21}=x+y-1-3t$ and $\psi_{10}=x+2y-5-1.5t$.
% Only samples inside $[0,3]^2$ and satisfying the indicated strict sector
% conditions are retained; $M_k$ is their count for each branch.
% The labels $21$, $10$, and $20$ match the two learned parent level sets and the
% outgoing branch, respectively.

\begin{figure}[htbp]
  \centering
  \includegraphics[width=\linewidth,keepaspectratio]{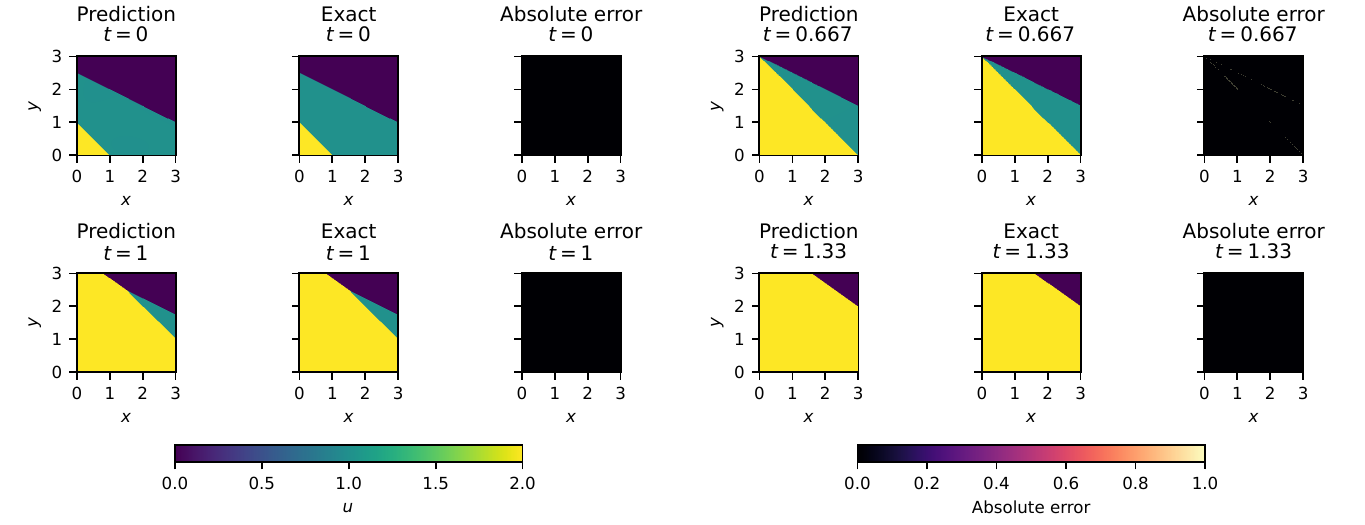}
  \caption{Predicted, exact, and absolute-error fields at four times for the two-dimensional Burgers branching problem.}
  \label{fig:burgers_2d_branching_fields}
\end{figure}

\begin{table}[t]
\centering
  \centering
  \caption{Field errors and approximate normal-distance RMSEs for the two-dimensional Burgers branching problem.}
  \label{tab:exp-2d-branching-error}
  \small
  \setlength{\tabcolsep}{3pt}
\sbox0{%
\begin{tabular}{lc}
    \hline
    Metric & Mean (sample standard deviation)\\
    \hline
    Space--time relative $L^2$ & \seedstat{7.450\times10^{-15}}{1.070\times10^{-14}}\\
    Final-slice relative $L^2$ & \seedstat{1.467\times10^{-14}}{2.161\times10^{-14}}\\
    Approx. normal-distance RMSE, $\Gamma_{21}$ & \seedstat{7.539\times10^{-16}}{3.867\times10^{-16}}\\
    Approx. normal-distance RMSE, $\Gamma_{10}$ & \seedstat{3.283\times10^{-16}}{2.141\times10^{-16}}\\
    Approx. normal-distance RMSE, $\Gamma_{20}$ & \seedstat{7.908\times10^{-16}}{5.354\times10^{-16}}\\
    \hline
  \end{tabular}}
\ifdim\wd0>\linewidth
  \resizebox{\linewidth}{!}{\usebox0}%
\else
  \usebox0
\fi

  \end{table}

\begin{table}[htbp]
\centering
  \caption{Predicted and exact parent-interface intersection coordinates for the two-dimensional Burgers branching problem.}
  \label{tab:exp-2d-branching-events}
  \small
  \setlength{\tabcolsep}{3pt}
\sbox0{%
\begin{tabular}{llrrr}
    \hline
    Event & Coordinate & Predicted & Exact & Absolute error\\
    \hline
    Entry & $t$ & \seedstat{0.66666667}{3.331\times10^{-16}} & $2/3$ & \seedstat{2.665\times10^{-15}}{3.331\times10^{-16}}\\
     & $x$ & \seedstat{2.528\times10^{-15}}{3.103\times10^{-15}} & $0$ & \seedstat{2.528\times10^{-15}}{3.103\times10^{-15}}\\
     & $y$ & \seedstat{3.00000000}{2.564\times10^{-16}} & $3$ & \seedstat{5.921\times10^{-16}}{2.564\times10^{-16}}\\
    Exit & $t$ & \seedstat{1.33333333}{4.441\times10^{-16}} & $4/3$ & \seedstat{4.441\times10^{-16}}{4.441\times10^{-16}}\\
     & $x$ & \seedstat{3.00000000}{2.564\times10^{-16}} & $3$ & \seedstat{1.036\times10^{-15}}{2.564\times10^{-16}}\\
     & $y$ & \seedstat{2.00000000}{1.667\times10^{-15}} & $2$ & \seedstat{1.110\times10^{-15}}{1.154\times10^{-15}}\\
    \hline
  \end{tabular}}
\ifdim\wd0>\linewidth
  \resizebox{\linewidth}{!}{\usebox0}%
\else
  \usebox0
\fi

\par\smallskip
\begin{minipage}{0.98\linewidth}\footnotesize
Parenthesized values are sample standard deviations. Absolute errors are computed before rounding the predicted coordinates.
\end{minipage}
\end{table}
\end{example}

\begin{example}[Curved rarefaction from a circular interface]

On $(x,y)\in[0,1]^2$, the governing equation is \eqref{eq:exp-2d-burgers-branching}, with the domain changed to $[0,1]^2$ and characteristic velocity $\mathbf c(u)=(u,u)$. The circular Riemann data are
\begin{equation}
  u(x,y,0)=
  \begin{cases}
    0, & (x-1)^2+(y-1)^2>R^2,\\
    1, & (x-1)^2+(y-1)^2<R^2,
  \end{cases}
  \qquad R=0.5.
  \label{eq:exp-2d-burgers-circle-ic}
\end{equation}

This example compares two fan representations with a global ELM+GN baseline.
The characteristic-informed fan uses the invariant
$\tau=(x-y)/\sqrt{2}$ to label the characteristic fibers. The geometric
normal-coordinate fan uses the construction in
Section~\ref{subsubsec:curved-rarefaction}. In all three modes, the ELMs use
32 fixed $\tanh$ features, and damped Gauss--Newton fits the
readouts with a 300\,s time limit per seed. Runs can terminate earlier
after consecutive rejected steps at the maximum damping.
Relative errors against the exact solution use a $200^3$ space--time
grid and a $200^2$ slice at $T=0.3$.

Figure~\ref{fig:burgers_curved_rarefaction} compares the three
final-time fields. The two fan representations resolve the transition
near the upper-right corner. The global ELM+GN baseline prediction differs from
zero over much of the region where the exact field vanishes. Table~\ref{tab:exp-2d-circle-error} summarizes the
errors over seeds 1234, 2345, and 3456.

\begin{figure}[htbp]
  \centering
  \includegraphics[width=0.98\linewidth]{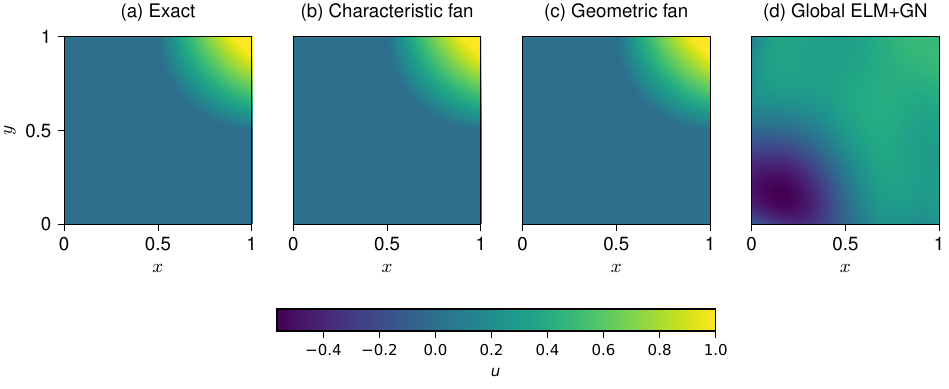}
  \caption{Circular Burgers rarefaction at $T=0.3$: (a) exact solution; predictions using (b) characteristic-informed coordinates, (c) geometric normal coordinates, and (d) the global ELM+GN baseline. All panels share the same color scale.}
  \label{fig:burgers_curved_rarefaction}
\end{figure}

\begin{table}[htbp]
  \centering\small
  \caption{Space--time and final-slice relative $L^2$ errors for the circular Burgers rarefaction.}
  \label{tab:exp-2d-circle-error}
  \renewcommand{\arraystretch}{1.4}
  \begin{tabular}{lcc}
    \hline
    Method & Space--time relative $L^2$ & Relative $L^2$ at $T=0.3$\\
    \hline
    Characteristic-informed coordinates & \seedstat{5.650\times10^{-4}}{2.140\times10^{-4}} & \seedstat{1.799\times10^{-3}}{4.557\times10^{-4}}\\
    Geometric normal coordinates & \seedstat{4.917\times10^{-4}}{2.003\times10^{-4}} & \seedstat{1.452\times10^{-3}}{7.261\times10^{-4}}\\
    \shortstack{Global ELM+GN\\baseline} & \seedstat{6.838\times10^{-1}}{1.750\times10^{-2}} & \seedstat{1.308\times10^{0}}{1.676\times10^{-2}}\\
    \hline
  \end{tabular}
\end{table}

\end{example}

\subsection{Shallow-water problems}

The one-dimensional shallow-water system is
\begin{equation}
  \frac{\partial}{\partial t}
  \begin{pmatrix}h\\hu\end{pmatrix}
  +\frac{\partial}{\partial x}
  \begin{pmatrix}hu\\hu^2+\tfrac12 gh^2\end{pmatrix}=0,
  \qquad g=9.81,
  \label{eq:exp-shallow-water}
\end{equation}

\begin{example}[Three-state shallow-water shock--shock interaction]

The reported run uses a prescribed two-shock pattern after the incoming shocks collide.

The governing equation is \eqref{eq:exp-shallow-water} with
\begin{equation}
  (h,u)(x,0)=
  \begin{cases}
    (2,0), & -4<x<-1,\\
    (1,0), & -1<x<1,\\
    (2,0), & 1<x<4.
  \end{cases}
  \label{eq:exp-swe-two-state-ic}
\end{equation}
Each initial jump generates a rarefaction propagating outward and a shock
propagating toward the center. Let $(h_*,u_*)$ be the intermediate state
between the rarefaction and shock issuing from $x=-1$. By symmetry, the
corresponding state on the right is $(h_*,-u_*)$. The analytical reference
combines those incoming solutions with the outgoing Riemann solution at
the exact collision, with left state $(h_*,u_*)$ and right state $(h_*,-u_*)$.

The computation covers $[-4,4]\times[0,0.45]$. Interior collocation
excludes times below $0.001$. Each ELM uses 32 fixed $\tanh$ features.
The Gauss--Newton budgets are 240\,s per seed before the collision and
60\,s for training the new central region and outgoing fronts.
Figure~\ref{fig:swe_two_state_event} shows the ELM+GN and
analytical-reference fields for water depth and velocity. The field
errors in Table~\ref{tab:exp-swe-interaction-error} use the
$200\times200$ space--time grid including the initial time. The exact
collision coordinates follow from the two incoming Riemann solutions.

\begin{figure}[htbp]
  \centering
  \includegraphics[width=0.96\linewidth]{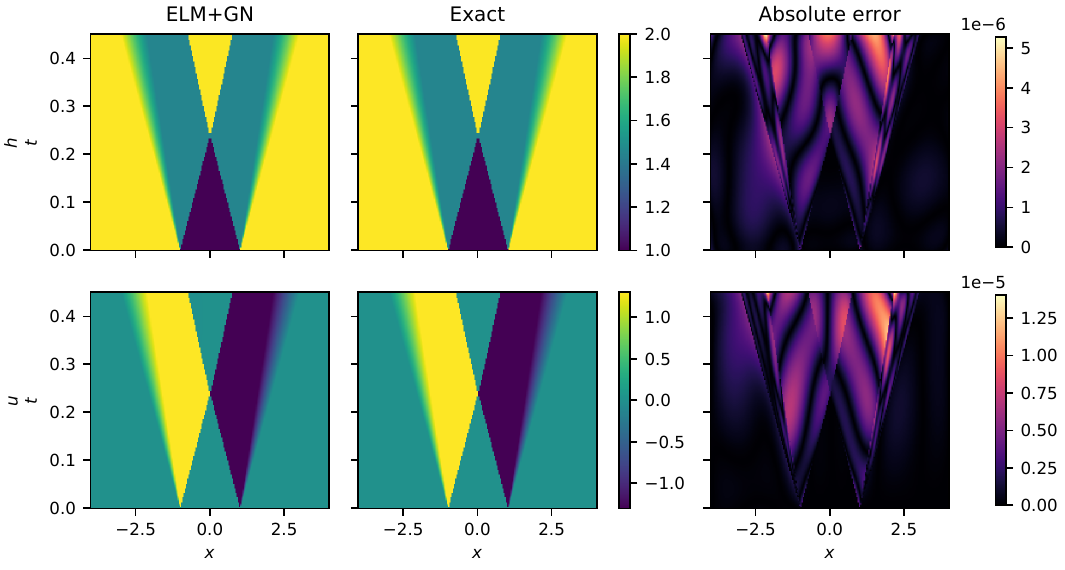}
  \caption{Predicted, analytical, and absolute-error fields for depth and velocity in the shallow-water shock--shock interaction.}
  \label{fig:swe_two_state_event}
\end{figure}

\begin{table}[htbp]
  \centering\small
  \caption{Field and collision-coordinate errors for the shallow-water shock--shock interaction.}
  \label{tab:exp-swe-interaction-error}
  \begin{tabular}{lcc}
    \hline
    Field & Relative $L^1$ & Relative $L^2$\\
    \hline
    $h$ & \seedstat{3.218\times10^{-7}}{7.378\times10^{-8}} & \seedstat{5.459\times10^{-7}}{1.198\times10^{-7}}\\
    $hu$ & \seedstat{4.047\times10^{-6}}{9.549\times10^{-7}} & \seedstat{4.500\times10^{-6}}{6.006\times10^{-7}}\\
    $u$ & \seedstat{3.218\times10^{-6}}{6.642\times10^{-7}} & \seedstat{3.515\times10^{-6}}{3.593\times10^{-7}}\\
    \hline
  \end{tabular}

  \medskip
  \begin{tabular}{lccc}
    \hline
    Event coordinate & Predicted & Exact & Absolute error\\
    \hline
    Time $t_\ast$ & \seedstat{0.239055562}{0.000000071} & $0.239055563$ & \seedstat{5.445\times10^{-8}}{2.508\times10^{-8}}\\
    Position $x_\ast$ & \seedstat{1.696\times10^{-7}}{1.262\times10^{-7}} & $0$ & \seedstat{1.696\times10^{-7}}{1.262\times10^{-7}}\\
    \hline
  \end{tabular}
\end{table}

\end{example}

\subsection{Euler Equations}

\begin{example}[Sod shock tube problem]

The Sod problem evaluates the simultaneous explicit representation of both rarefaction boundaries, a contact discontinuity, and a shock in a three-family system \cite{Sod1978,Toro2009}.

The one-dimensional Euler equations are
\begin{equation}
  \frac{\partial }{\partial t}
  \begin{pmatrix}\rho\\\rho u\\E\end{pmatrix}
  +\frac{\partial }{\partial x}
  \begin{pmatrix}\rho u\\\rho u^2+p\\u(E+p)\end{pmatrix}=0,
  \qquad
  E=\frac{p}{\gamma-1}+\frac12\rho u^2,
  \label{eq:exp-euler}
\end{equation}
The three Euler characteristic eigenvalues are
\begin{equation}
  \lambda_1=u-c,
  \qquad
  \lambda_2=u,
  \qquad
  \lambda_3=u+c,
  \qquad
  c=\sqrt{\frac{\gamma p}{\rho}}.
  \label{eq:exp-euler-eigenvalues}
\end{equation}
with $\gamma=1.4$ and Sod data
\begin{equation}
  (\rho,u,p)(x,0)=
  \begin{cases}
    (1.0,0,1.0), & -0.5\leq x<0,\\
    (0.125,0,0.1), & 0<x\leq0.5.
  \end{cases}
  \label{eq:exp-sod-ic}
\end{equation}

The field errors and training histories use a $500\times80$ diagnostic grid.
Field errors use the exact Sod Riemann solution \cite{Toro2009} on
$[-0.5,0.5]\times[0,0.2]$. Interior PDE collocation uses $t\in[0.01,0.2]$.
Interface RMSEs use 1200 times on $[0,0.2]$. The Contact + shock mode
retains the contact and shock and uses a regional network to the left
of the contact. The finite-volume comparison uses 4096 cells.

Figures~\ref{fig:sod_rel_time} and \ref{fig:sod} show the training
histories and profiles. Table~\ref{tab:exp-sod-error} compares the density, velocity, pressure, and interface errors.

\begin{figure}[htbp]
  \centering
  \includegraphics[width=0.96\linewidth]{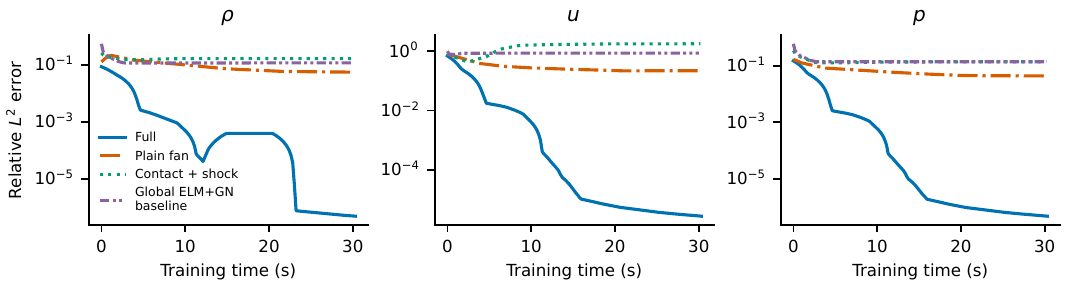}
  \caption{Training-time relative $L^2$ errors in density, velocity, and pressure for the Euler Sod shock tube.}
  \label{fig:sod_rel_time}
\end{figure}

\begin{figure}[htbp]
  \centering
  \includegraphics[width=0.91\linewidth]{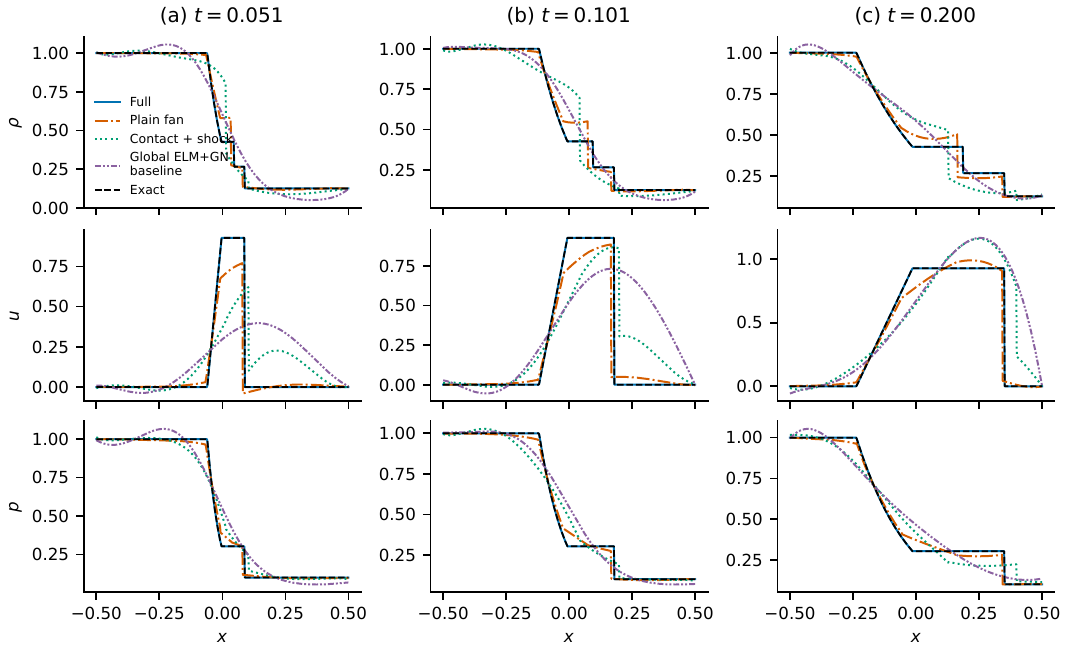}
  \caption{Euler Sod profiles in density, velocity, and pressure for the four neural modes and the exact solution.}
  \label{fig:sod}
\end{figure}

The additional neural baselines in Table~\ref{tab:exp-sod-error} use the same
30\,s GPU wall-clock budget. The weighted-loss hard-constraint PINN
(WHC-PINN) adaptation uses velocity-gradient weighting and a global
conservation penalty \cite{GhoreishiNaderan2026}. The solver
configurations are given in \ref{subsec:external-baseline-configs}.

Two single-seed results supplement the 30\,s comparison. Continuing
WFA + MLP with Adam to a cumulative budget of 300\,s tests whether
the same wave-aware representation can attain lower errors with
trainable MLPs and a first-order optimizer given more time. The run
retains the 30\,s checkpoint weights and starts a fresh Adam optimizer
at the joint-training learning rates. All three field errors decrease
relative to the 30\,s checkpoint. The 300\,s WHC-PINN adaptation is
trained from initialization using the longer Adam/L-BFGS schedule.
Each 300\,s result uses seed 1234.

\begin{table}[htbp]
  \centering\small
  \renewcommand{\arraystretch}{1.04}
  \setlength{\tabcolsep}{4pt}
  \caption{Field errors, interface RMSEs, and wall times for the Euler Sod shock tube.}
  \label{tab:exp-sod-error}
  \resizebox{\linewidth}{!}{%
  \begin{tabular}{@{}lrrrrrr@{}}
    \hline
    \multicolumn{7}{@{}l}{\textbf{(a) Field errors}}\\
    & \multicolumn{3}{c}{Relative $L^1$} & \multicolumn{3}{c}{Relative $L^2$}\\
    \cline{2-4}\cline{5-7}
    Method & $\rho$ & $u$ & $p$ & $\rho$ & $u$ & $p$\\
    \hline
    \multicolumn{7}{@{}l}{\textit{Ablations and finite-volume comparison}}\\
    WFA + ELM+GN (Full) & \seedstat{2.983\times10^{-7}}{1.490\times10^{-7}} & \seedstat{3.050\times10^{-6}}{1.727\times10^{-6}} & \seedstat{3.066\times10^{-7}}{1.633\times10^{-7}} & \seedstat{4.729\times10^{-7}}{2.454\times10^{-7}} & \seedstat{2.675\times10^{-6}}{1.514\times10^{-6}} & \seedstat{4.695\times10^{-7}}{2.481\times10^{-7}}\\
    Plain fan & \seedstat{3.263\times10^{-2}}{3.883\times10^{-3}} & \seedstat{1.700\times10^{-1}}{2.004\times10^{-2}} & \seedstat{2.731\times10^{-2}}{3.086\times10^{-3}} & \seedstat{5.673\times10^{-2}}{5.444\times10^{-3}} & \seedstat{2.186\times10^{-1}}{7.291\times10^{-3}} & \seedstat{4.344\times10^{-2}}{1.970\times10^{-3}}\\
    Contact + shock & \seedstat{1.379\times10^{-1}}{2.805\times10^{-2}} & \seedstat{1.814\times10^{0}}{1.080\times10^{0}} & \seedstat{1.088\times10^{-1}}{1.931\times10^{-2}} & \seedstat{1.703\times10^{-1}}{2.498\times10^{-2}} & \seedstat{1.779\times10^{0}}{1.124\times10^{0}} & \seedstat{1.390\times10^{-1}}{2.517\times10^{-2}}\\
    Global ELM+GN (32 features) & \seedstat{1.085\times10^{-1}}{3.504\times10^{-3}} & \seedstat{1.080\times10^{0}}{2.749\times10^{-1}} & \seedstat{1.262\times10^{-1}}{3.894\times10^{-3}} & \seedstat{1.198\times10^{-1}}{3.644\times10^{-3}} & \seedstat{8.619\times10^{-1}}{2.297\times10^{-1}} & \seedstat{1.387\times10^{-1}}{1.791\times10^{-3}}\\
    WENO5-Z & \(2.538\times10^{-4}\) & \(1.191\times10^{-3}\) & \(1.878\times10^{-4}\) & \(3.005\times10^{-3}\) & \(1.700\times10^{-2}\) & \(2.240\times10^{-3}\)\\
    \hline
    \multicolumn{7}{@{}l}{\textit{Additional neural baselines}}\\
    WFA + MLP (Adam) & \seedstat{4.385\times10^{-2}}{6.270\times10^{-3}} & \seedstat{2.211\times10^{-1}}{3.562\times10^{-2}} & \seedstat{3.846\times10^{-2}}{8.096\times10^{-3}} & \seedstat{5.467\times10^{-2}}{6.838\times10^{-3}} & \seedstat{3.290\times10^{-1}}{2.817\times10^{-2}} & \seedstat{5.215\times10^{-2}}{6.779\times10^{-3}}\\
    WFA + MLP (Adam/L-BFGS) & \seedstat{3.257\times10^{-2}}{6.010\times10^{-3}} & \seedstat{1.232\times10^{-1}}{1.430\times10^{-2}} & \seedstat{2.571\times10^{-2}}{5.888\times10^{-3}} & \seedstat{3.864\times10^{-2}}{5.932\times10^{-3}} & \seedstat{2.012\times10^{-1}}{1.847\times10^{-2}} & \seedstat{3.568\times10^{-2}}{5.328\times10^{-3}}\\
    Global ELM+GN (256 features) & \seedstat{1.017\times10^{-1}}{2.152\times10^{-3}} & \seedstat{9.098\times10^{-1}}{2.025\times10^{-2}} & \seedstat{1.272\times10^{-1}}{2.621\times10^{-3}} & \seedstat{1.178\times10^{-1}}{3.923\times10^{-3}} & \seedstat{7.069\times10^{-1}}{1.751\times10^{-2}} & \seedstat{1.455\times10^{-1}}{3.800\times10^{-3}}\\
    Fixed-partition ELM+GN & \seedstat{6.335\times10^{-2}}{2.101\times10^{-3}} & \seedstat{4.836\times10^{-1}}{2.402\times10^{-2}} & \seedstat{6.749\times10^{-2}}{2.271\times10^{-3}} & \seedstat{8.669\times10^{-2}}{3.154\times10^{-3}} & \seedstat{4.496\times10^{-1}}{1.661\times10^{-2}} & \seedstat{8.532\times10^{-2}}{1.952\times10^{-3}}\\
    WHC-PINN adaptation & \seedstat{1.116\times10^{-1}}{6.440\times10^{-3}} & \seedstat{5.992\times10^{-1}}{3.881\times10^{-2}} & \seedstat{1.120\times10^{-1}}{1.485\times10^{-3}} & \seedstat{1.176\times10^{-1}}{7.748\times10^{-3}} & \seedstat{4.741\times10^{-1}}{2.636\times10^{-2}} & \seedstat{1.231\times10^{-1}}{1.651\times10^{-3}}\\
    \hline
    \multicolumn{7}{@{}l}{\textit{Extended runs (seed 1234)}}\\
    WFA + MLP (Adam, 300 s) & $3.959\times10^{-4}$ & $2.118\times10^{-3}$ & $4.151\times10^{-4}$ & $3.159\times10^{-3}$ & $1.797\times10^{-3}$ & $5.258\times10^{-4}$\\
    WHC-PINN adaptation (300 s) & \(6.452\times10^{-2}\) & \(3.508\times10^{-1}\) & \(4.168\times10^{-2}\) & \(8.574\times10^{-2}\) & \(4.573\times10^{-1}\) & \(5.483\times10^{-2}\)\\
    \hline
  \end{tabular}%
  }
  \par\medskip
  \resizebox{\linewidth}{!}{%
  \begin{tabular}{@{}lrrrrr@{}}
    \hline
    \multicolumn{6}{@{}l}{\textbf{(b) Interface RMSEs and wall times}}\\
    Method & Fan $j=0$ & Fan $j=1$ & Contact & Shock & Wall time (s)\\
    \hline
    \multicolumn{6}{@{}l}{\textit{Ablations and finite-volume comparison}}\\
    WFA + ELM+GN (Full) & \seedstat{9.909\times10^{-9}}{5.711\times10^{-9}} & \seedstat{5.105\times10^{-7}}{3.078\times10^{-7}} & \seedstat{5.078\times10^{-8}}{2.853\times10^{-8}} & \seedstat{1.102\times10^{-7}}{5.430\times10^{-8}} & \seedstat{30.56}{0.24}\\
    Plain fan & \seedstat{5.771\times10^{-3}}{1.707\times10^{-3}} & \seedstat{1.851\times10^{-2}}{3.455\times10^{-3}} & \seedstat{1.662\times10^{-2}}{1.460\times10^{-3}} & \seedstat{7.922\times10^{-3}}{4.480\times10^{-4}} & \seedstat{30.30}{0.11}\\
    Contact + shock & -- & -- & \seedstat{5.255\times10^{-2}}{5.060\times10^{-3}} & \seedstat{3.002\times10^{-2}}{4.649\times10^{-3}} & \seedstat{30.23}{0.03}\\
    Global ELM+GN (32 features) & -- & -- & -- & -- & \seedstat{30.01}{0.01}\\
    WENO5-Z & -- & -- & -- & -- & 30.24\\
    \hline
    \multicolumn{6}{@{}l}{\textit{Additional neural baselines}}\\
    WFA + MLP (Adam) & \seedstat{2.270\times10^{-3}}{3.855\times10^{-4}} & \seedstat{1.798\times10^{-2}}{3.771\times10^{-3}} & \seedstat{1.670\times10^{-2}}{3.234\times10^{-3}} & \seedstat{2.074\times10^{-2}}{2.289\times10^{-3}} & \seedstat{30.18}{0.08}\\
    WFA + MLP (Adam/L-BFGS) & \seedstat{1.722\times10^{-3}}{1.685\times10^{-4}} & \seedstat{1.024\times10^{-2}}{1.993\times10^{-3}} & \seedstat{9.005\times10^{-3}}{2.395\times10^{-3}} & \seedstat{8.888\times10^{-3}}{1.440\times10^{-3}} & \seedstat{30.24}{0.06}\\
    Global ELM+GN (256 features) & -- & -- & -- & -- & \seedstat{30.33}{0.26}\\
    Fixed-partition ELM+GN & -- & -- & -- & -- & \seedstat{31.67}{1.15}\\
    WHC-PINN adaptation & -- & -- & -- & -- & \seedstat{30.38}{0.11}\\
    \hline
    \multicolumn{6}{@{}l}{\textit{Extended runs (seed 1234)}}\\
    WFA + MLP (Adam, 300 s) & \(1.036\times10^{-5}\) & \(3.935\times10^{-4}\) & \(1.354\times10^{-4}\) & \(5.509\times10^{-5}\) & \(300.19\)\\
    WHC-PINN adaptation (300 s) & -- & -- & -- & -- & \(300.39\)\\
    \hline
  \end{tabular}%
  }
  \par\smallskip
  \begin{minipage}{\linewidth}
  \footnotesize
  \end{minipage}
\end{table}

\end{example}

\begin{figure}[htbp]
  \centering
  \includegraphics[width=0.96\linewidth]{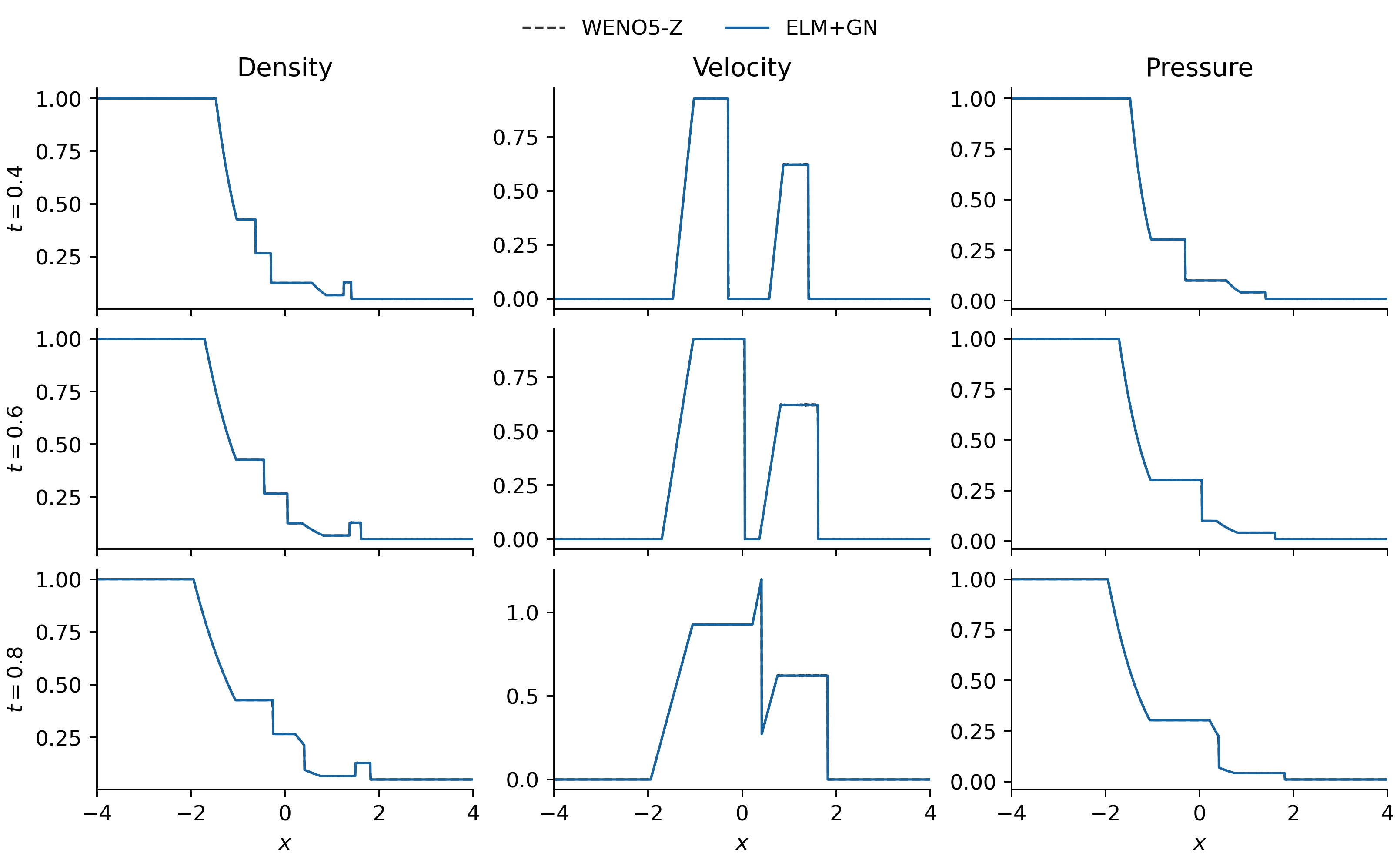}
  \caption{Predicted and WENO5-Z profiles for the Euler shock--rarefaction interaction at $t=0.4$, $0.6$, and $0.8$.}
  \label{fig:euler-interaction-slices}
\end{figure}

\begin{figure}[htbp]
  \centering
  \begin{minipage}[c]{0.48\linewidth}
    \centering
    \includegraphics[width=\linewidth]{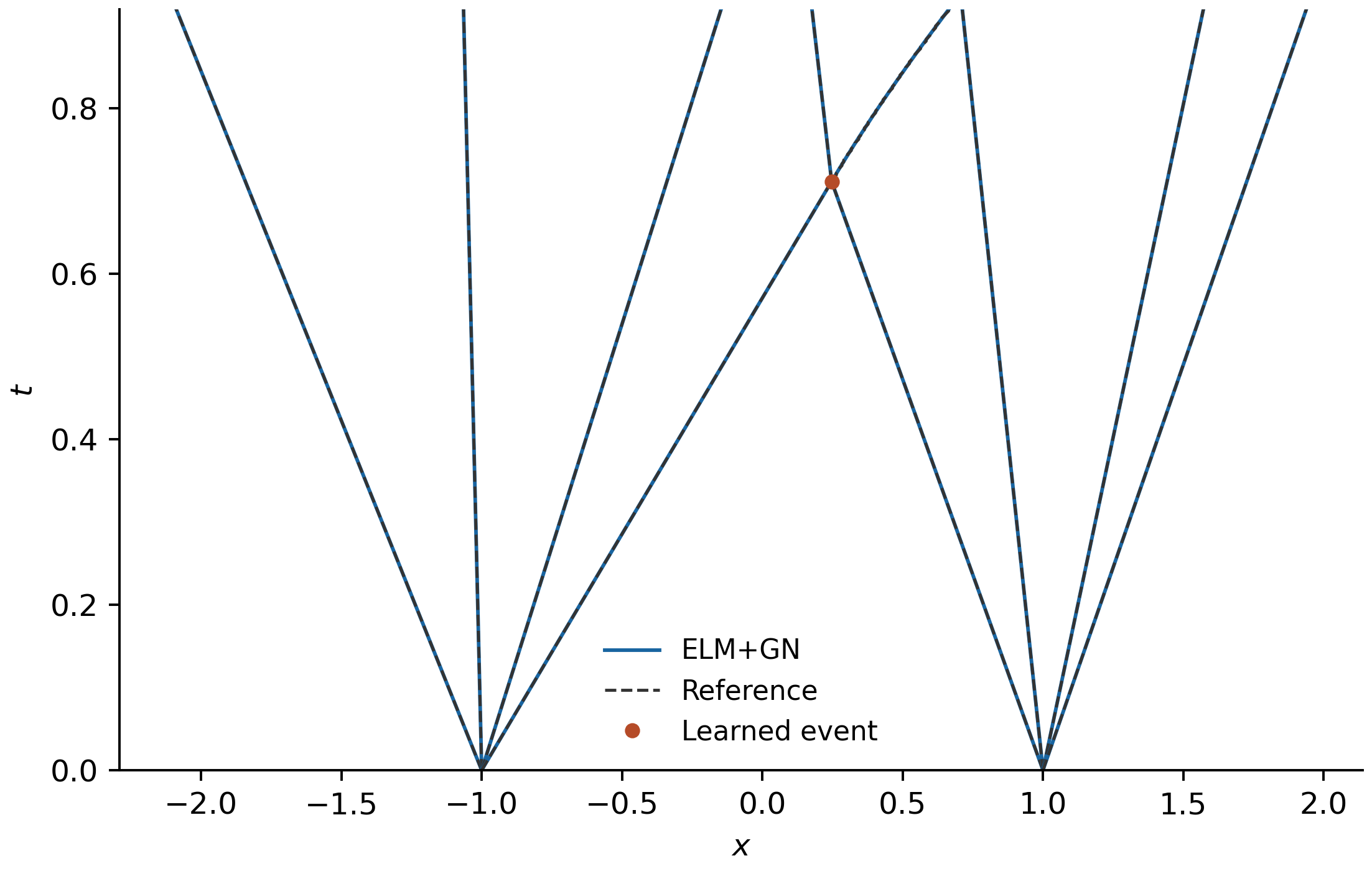}
    \caption{Learned and reference wave trajectories for the Euler shock--rarefaction interaction.}
    \label{fig:euler-interaction-wave-diagram}
  \end{minipage}\hfill
  \begin{minipage}[c]{0.50\linewidth}
    \centering\footnotesize
    \captionof{table}{Event coordinates and absolute errors for the Euler shock--rarefaction interaction.}
    \label{tab:exp-euler-interaction-event}
    \setlength{\tabcolsep}{2pt}
    \begin{tabular}{@{}lrrr@{}}
      \hline
      Coordinate & Predicted & Exact & \shortstack{Absolute\\error}\\
      \hline
      $t_\ast$ & \seedstat{0.71162672}{1.364\times10^{-6}} & $0.71162823$ & \seedstat{1.502\times10^{-6}}{1.364\times10^{-6}}\\
      $x_\ast$ & \seedstat{0.24688142}{2.695\times10^{-6}} & $0.24688348$ & \seedstat{2.056\times10^{-6}}{2.695\times10^{-6}}\\
      \hline
    \end{tabular}
  \end{minipage}
\end{figure}

% \FloatBarrier
\begin{example}[Euler shock--rarefaction-boundary interaction]
This benchmark tests the collision between a right-going shock (from $x=-1$) and the left rarefaction boundary $j=0$ (from $x=1$) for the Euler system \eqref{eq:exp-euler}--\eqref{eq:exp-euler-eigenvalues} with $\gamma=1.4$ on $(x,t)\in[-4,4]\times[0,0.92]$:
\begin{equation}
  (\rho,u,p)(x,0)=
  \begin{cases}
    (1,0,1), & -4<x<-1,\\
    (0.125,0,0.1), & -1<x<1,\\
    (0.05,0,0.01), & 1<x<4.
  \end{cases}
  \label{eq:exp-euler-interaction-ic}
\end{equation}
The incoming topology is trained on the fixed look-ahead window $[0.01,0.92]$ (140\,s GPU budget per seed) to detect the interface crossing; at the detected event, incoming networks are frozen and the newly spawned region, trace, and two fronts are trained up to $T=0.92$ (60\,s budget).

The numerical reference uses finite-difference WENO5-Z with global Lax--Friedrichs splitting~\cite{BorgesCarmonaCostaDon2008} and SSP-RK3~\cite{GottliebShuTadmor2001} on 4000 cells (CFL $0.45$), interpolated onto a $200\times200$ diagnostic grid over $[-4,4]\times[0.01,0.92]$. Prior to the exact collision time $t_\ast^{\mathrm{ref}}$ (computed from the two isolated Riemann solutions~\cite{Toro2009}), both ELM+GN and WENO5-Z are also evaluated directly against the exact assembled solution on the 154 pre-event time levels ($t<t_\ast^{\mathrm{ref}}$); post-event errors use $t\geq t_\ast^{\mathrm{ref}}$. Figures~\ref{fig:euler-interaction-slices} and \ref{fig:euler-interaction-wave-diagram} display the solution profiles and wave trajectories, and Tables~\ref{tab:exp-euler-interaction-error} and \ref{tab:exp-euler-interaction-event} report the field and event-localization errors. Notably, pre-event ELM+GN errors against the exact solution are two to three orders of magnitude smaller than those of WENO5-Z, indicating that the full-domain discrepancy in Table~\ref{tab:exp-euler-interaction-error} is largely governed by WENO5-Z numerical dissipation.
\end{example}

\begin{table}[htbp]
  \centering\small
  \caption{Relative field errors for the Euler shock--rarefaction interaction.}
  \label{tab:exp-euler-interaction-error}
  \resizebox{\linewidth}{!}{%
  \begin{tabular}{lrrrrrrr}
    \hline
    & \multicolumn{3}{c}{ELM+GN vs.\ WENO5-Z}
    & \multicolumn{2}{c}{Pre-event ELM+GN vs.\ exact}
    & \multicolumn{2}{c}{Pre-event WENO5-Z vs.\ exact}\\
    \cline{2-4}\cline{5-6}\cline{7-8}
    Quantity & Full $L^1$ & Full $L^2$ & Post $L^2$ & $L^1$ & $L^2$ & $L^1$ & $L^2$\\
    \hline
    Density $\rho$ & \seedstat{6.874\times10^{-4}}{2.207\times10^{-7}} & \seedstat{4.572\times10^{-3}}{6.284\times10^{-8}} & \seedstat{4.539\times10^{-3}}{2.113\times10^{-7}} & \seedstat{1.219\times10^{-6}}{3.927\times10^{-7}} & \seedstat{1.642\times10^{-6}}{8.430\times10^{-7}} & \(6.780\times10^{-4}\) & \(4.581\times10^{-3}\)\\
    Velocity $u$ & \seedstat{4.709\times10^{-3}}{5.180\times10^{-6}} & \seedstat{3.297\times10^{-2}}{3.766\times10^{-7}} & \seedstat{2.080\times10^{-2}}{1.346\times10^{-6}} & \seedstat{1.617\times10^{-5}}{7.396\times10^{-6}} & \seedstat{1.241\times10^{-5}}{6.447\times10^{-6}} & \(6.046\times10^{-3}\) & \(3.936\times10^{-2}\)\\
    Pressure $p$ & \seedstat{4.800\times10^{-4}}{3.539\times10^{-7}} & \seedstat{3.913\times10^{-3}}{7.837\times10^{-8}} & \seedstat{2.804\times10^{-3}}{4.122\times10^{-7}} & \seedstat{7.820\times10^{-7}}{2.554\times10^{-7}} & \seedstat{8.148\times10^{-7}}{2.047\times10^{-7}} & \(4.863\times10^{-4}\) & \(4.161\times10^{-3}\)\\
    \hline
  \end{tabular}%
  }
\end{table}

\FloatBarrier
\subsection{Ideal magnetohydrodynamics}
\label{subsec:exp-brio-wu}

\begin{example}[Brio-Wu shock tube problem]

The Brio--Wu shock tube tests the representation of a compound wave in
one-dimensional ideal magnetohydrodynamics \cite{BrioWu1988}.

The conserved
state is $\mathbf U=(\rho,\rho u,\rho v,\rho w,E,B_y,B_z)^{\mathsf T}$,
where $(u,v,w)$ is velocity and $\mathbf B=(B_x,B_y,B_z)$ is the magnetic
field with constant $B_x$. The flux in $\mathbf U_t+\mathbf F(\mathbf U)_x=0$ is
\begin{equation}
 \mathbf F(\mathbf U)=
 \begin{pmatrix}
   \rho u\\
   \rho u^2+p_{\rm tot}-B_x^2\\
   \rho uv-B_xB_y\\
   \rho uw-B_xB_z\\
   (E+p_{\rm tot})u-B_x(uB_x+vB_y+wB_z)\\
   u B_y-v B_x\\
   u B_z-w B_x
 \end{pmatrix},
 \qquad
 \begin{aligned}
   p_{\rm tot}&=p+\tfrac12|\mathbf B|^2,\\
   E&=\frac{p}{\gamma-1}+\tfrac12\rho(u^2+v^2+w^2)
     +\tfrac12|\mathbf B|^2.
 \end{aligned}
\end{equation}
We set $\gamma=2$, $B_x=0.75$, and
\begin{equation}
 (\rho,u,v,w,p,B_y,B_z)(x,0)=
 \begin{cases}
 (1,0,0,0,1,1,0), & 0\leq x<0.5,\\
 (0.125,0,0,0,0.1,-1,0), & 0.5<x\leq 1.
 \end{cases}
\end{equation}
The computation runs to $T=0.1$, with interior times sampled in $[0.001,0.1]$.

For the contact in the selected coplanar Brio--Wu branch, the normal field is fixed at $B_n=B_x=0.75\ne0$. Writing $s_c$ for the contact speed, the full MHD Rankine--Hugoniot relations with zero mass flux relative to the contact give
\begin{equation}
 \begin{aligned}
  s_c&=u^-=u^+,\qquad [v]=[w]=[p]=0,\\
  [B_y]&=[B_z]=0,\qquad B_x^-=B_x^+=0.75.
 \end{aligned}
 \label{eq:brio-contact-conditions}
\end{equation}
The density and entropy may jump. In the contact loss, we penalize $u^\pm-s_c$ and the jumps of $v,w,p,B_y,B_z$, together with the full Rankine--Hugoniot residual; $B_x$ is fixed throughout the model. These contact conditions apply to the material contact, separately from the intermediate shock in the compound wave.

The seven characteristic speeds are $u$, $u\pm c_a$, $u\pm c_s$, and
$u\pm c_f$. With $a^2=\gamma p/\rho$, $b^2=|\mathbf B|^2/\rho$, and
$c_a^2=B_x^2/\rho$, the fast and slow speeds are given by
\begin{equation}
 c_{f,s}^2=\tfrac12\left(a^2+b^2
 \pm\sqrt{(a^2+b^2)^2-4a^2c_a^2}\right),
\end{equation}
with the plus sign for $c_f$.
% The prescribed coplanar pattern consists,
% from left to right, of a fast rarefaction, a compound shock and slow
% rarefaction, a contact, a right-going slow shock, and a fast rarefaction.
% The compound shock shares its
% front with the adjacent slow-fan boundary, giving eight fronts and nine
% regions in total. At the shared front, the fan-side characteristic speed is $u-c_s$.
% The intermediate regional states start from approximate constant guesses. An
% independent TraceNet supplies the state on the fan side of the shock,
% which enters the Rankine--Hugoniot and sonic attachment residuals and the
% endpoint interpolant of the compound FanNet. The ELMs have one hidden layer
% with eight fixed $\tanh$ features. We use 96 PDE points per region and 128
% interface time samples. Each seed has a 1200\,s optimization budget.

Because the Brio--Wu data admit multiple solutions~\cite{TakahashiYamada2013}, evaluation uses a semi-analytical self-similar reference for the prescribed coplanar compound branch on a $500\times80$ grid over $[0,1]\times[0.001,0.1]$ (80 time samples for interface RMSEs; 800 spatial points per slice for profiles). The out-of-plane components $w$ and $B_z$ vanish identically in both the reference and neural predictions.

Figure~\ref{fig:brio-wu-slices} compares the state profiles at four times, and Table~\ref{tab:brio-wu-fields}(a) reports the neural field errors alongside a serial finite-volume run using componentwise WENO5-Z~\cite{BorgesCarmonaCostaDon2008}, HLLD fluxes~\cite{MiyoshiKusano2005}, and SSP-RK3~\cite{GottliebShuTadmor2001} (4096 cells, CFL $0.3$, 37.51\,s CPU). The neural runs use eight fixed $\tanh$ features per network and a 1200\,s GPU budget per seed. Under these unequal runtime budgets, ELM+GN attains lower mean relative $L^1$ and $L^2$ errors across all five nonzero components on the common diagnostic grid for the selected solution branch. Table~\ref{tab:brio-wu-fronts}(b) and Figure~\ref{fig:brio-wu-fronts}(a) summarize the explicit interface trajectories, including the compound shock shared with fan boundary $j=0$ (mean RMSE $5.183\times10^{-5}$). As shown in Figure~\ref{fig:brio-wu-fronts}(b), $u$, $v$, $p$, and $B_y$ converge within 5\% of their final errors by roughly 550\,s, while $\rho$ refines further from $5.84\times10^{-3}$ to $5.03\times10^{-3}$.

\begin{figure}[htbp]
  \centering
  \includegraphics[width=0.96\linewidth]{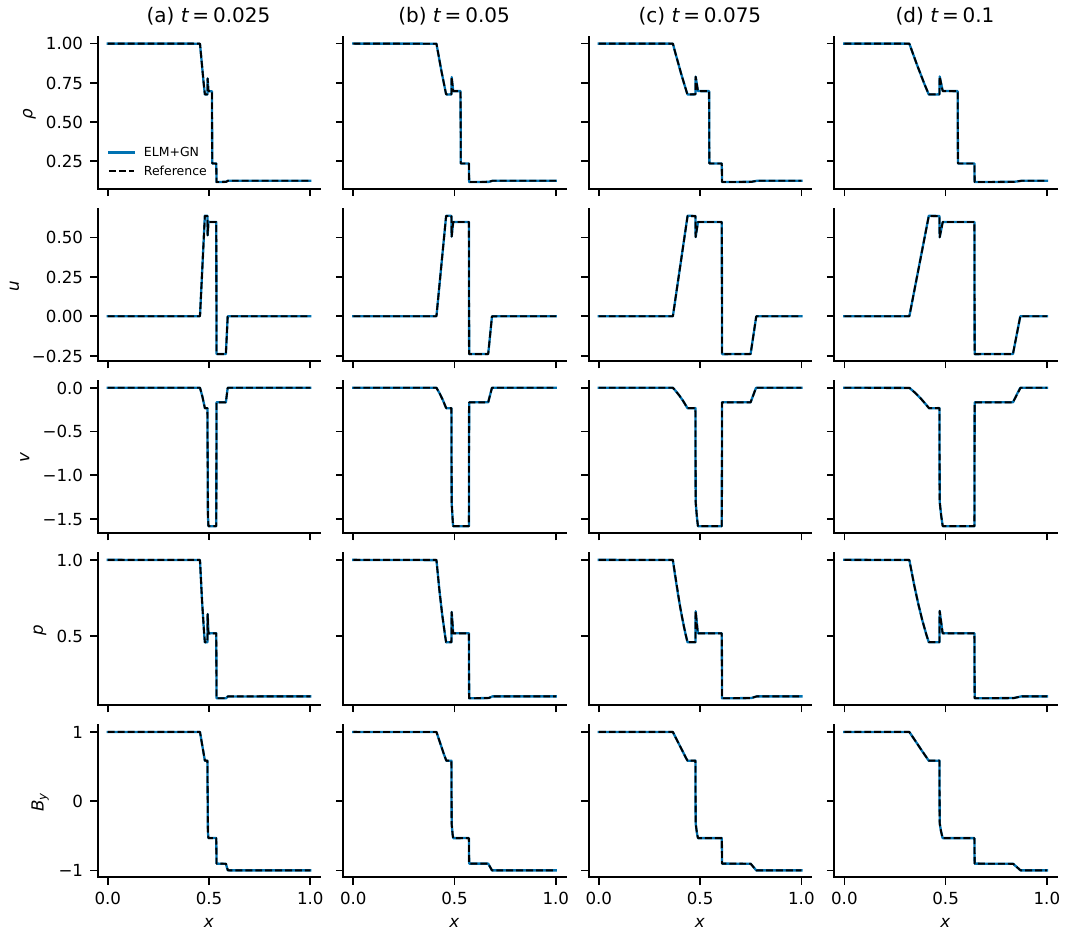}
  \caption{Predicted and reference profiles of $\rho$, $u$, $v$, $p$, and $B_y$ at four times for the Brio--Wu shock tube.}
  \label{fig:brio-wu-slices}
\end{figure}

\begin{figure}[htbp]
  \centering
  \includegraphics[width=0.82\linewidth]{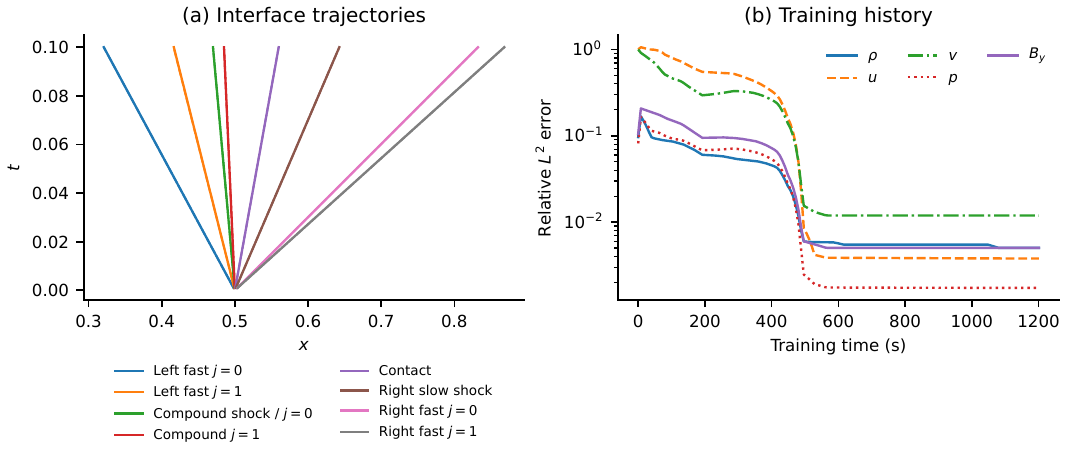}
  \caption{Interface trajectories and training-time relative $L^2$ errors for the Brio--Wu shock tube.}
  \label{fig:brio-wu-fronts}
\end{figure}

\begin{table}[htbp]
  \centering\small\renewcommand{\arraystretch}{1.15}
  \caption{Field errors and interface position RMSEs against the selected Brio--Wu solution branch.}
  \label{tab:brio-wu-fields}
  \label{tab:brio-wu-fronts}
  \setlength{\tabcolsep}{3pt}
  \textbf{(a) Field errors}\par\smallskip
  \begin{tabular}{@{}lrrrrrr@{}}
    \hline
    & \multicolumn{4}{c}{ELM+GN} & \multicolumn{2}{c}{WENO5-Z + HLLD}\\
    \cline{2-5}\cline{6-7}
    Field & Absolute $L^1$ & Absolute $L^2$ & Relative $L^1$ & Relative $L^2$ & Relative $L^1$ & Relative $L^2$\\
    \hline
    $\rho$ & \seedstat{1.400\times10^{-4}}{1.039\times10^{-4}} & \seedstat{3.508\times10^{-3}}{1.951\times10^{-3}} & \seedstat{2.488\times10^{-4}}{1.848\times10^{-4}} & \seedstat{5.026\times10^{-3}}{2.795\times10^{-3}} & $9.910\times10^{-4}$ & $8.237\times10^{-3}$\\
    $u$ & \seedstat{2.728\times10^{-4}}{2.096\times10^{-4}} & \seedstat{8.807\times10^{-4}}{6.823\times10^{-4}} & \seedstat{2.494\times10^{-3}}{1.916\times10^{-3}} & \seedstat{3.787\times10^{-3}}{2.934\times10^{-3}} & $1.333\times10^{-2}$ & $6.103\times10^{-2}$\\
    $v$ & \seedstat{1.829\times10^{-4}}{1.185\times10^{-4}} & \seedstat{5.593\times10^{-3}}{4.828\times10^{-3}} & \seedstat{1.104\times10^{-3}}{7.153\times10^{-4}} & \seedstat{1.192\times10^{-2}}{1.029\times10^{-2}} & $9.763\times10^{-3}$ & $5.151\times10^{-2}$\\
    $w$ & \seedstat{0}{0} & \seedstat{0}{0} & -- & -- & -- & --\\
    $p$ & \seedstat{1.983\times10^{-4}}{1.363\times10^{-4}} & \seedstat{1.185\times10^{-3}}{9.396\times10^{-4}} & \seedstat{3.652\times10^{-4}}{2.511\times10^{-4}} & \seedstat{1.732\times10^{-3}}{1.373\times10^{-3}} & $1.160\times10^{-3}$ & $1.104\times10^{-2}$\\
    $B_y$ & \seedstat{1.876\times10^{-4}}{1.407\times10^{-4}} & \seedstat{4.723\times10^{-3}}{4.076\times10^{-3}} & \seedstat{2.023\times10^{-4}}{1.518\times10^{-4}} & \seedstat{5.028\times10^{-3}}{4.339\times10^{-3}} & $1.002\times10^{-3}$ & $1.034\times10^{-2}$\\
    $B_z$ & \seedstat{0}{0} & \seedstat{0}{0} & -- & -- & -- & --\\
    \hline
  \end{tabular}

  \medskip
  \textbf{(b) Interface position RMSEs}\par\smallskip
  \footnotesize
  \setlength{\tabcolsep}{2pt}
  \begin{tabularx}{\linewidth}{@{}l*{8}{>{\centering\arraybackslash}X}@{}}
    \hline
    Interface & \shortstack{Left fast fan\\$j=0$}
      & \shortstack{Left fast fan\\$j=1$}
      & \shortstack{Compound\\shock and fan\\$j=0$}
      & \shortstack{Compound fan\\$j=1$}
      & Contact & \shortstack{Right slow\\shock}
      & \shortstack{Right fast fan\\$j=0$}
      & \shortstack{Right fast fan\\$j=1$}\\
    \hline
    RMSE & \seedstat{2.183\times10^{-5}}{2.523\times10^{-5}} & \seedstat{2.470\times10^{-4}}{2.469\times10^{-4}} & \seedstat{5.183\times10^{-5}}{4.394\times10^{-5}} & \seedstat{6.592\times10^{-5}}{5.620\times10^{-5}} & \seedstat{4.715\times10^{-5}}{4.308\times10^{-5}} & \seedstat{8.221\times10^{-6}}{4.842\times10^{-6}} & \seedstat{6.501\times10^{-5}}{7.852\times10^{-5}} & \seedstat{5.095\times10^{-5}}{3.828\times10^{-5}}\\
    \hline
  \end{tabularx}
\end{table}

\end{example}

\FloatBarrier
\section{Conclusions}
\label{sec:conclusions}

We have presented an event-driven, wave-family-aware neural method for hyperbolic conservation laws that combines explicit tracking of shocks and contact discontinuities, endpoint-matched rarefaction representations, and dynamic topology reconstruction. By separating locally smooth regional approximation from moving wave geometry, the framework adapts its interface--region decomposition as discontinuities emerge or interact. For two-dimensional scalar rarefactions, the proposed characteristic-fiber and geometric normal-fiber coordinates provide structured interior parameterizations; in particular, the normal-fiber chart avoids prior knowledge of global characteristic curves and offers a geometric pathway toward more general fluxes and higher-dimensional interfaces.

The one-dimensional ablation studies reveal two central methodological insights. First, explicitly resolving jump discontinuities alone (\emph{shock-only}) or enforcing continuity across rarefaction edges through soft penalties (\emph{plain fan}) remains insufficient, because weak derivative kinks at characteristic boundaries still degrade smooth regional approximations. The endpoint-matched FanNet representation enforces trace continuity and accommodates derivative jumps at the fan boundaries and consistently accounts for multi-order-of-magnitude accuracy gains over the tested neural variants. Second, the results clarify a key representation condition for fixed-feature neural solvers: once strong discontinuities and weak derivative kinks are factored into an explicit interface topology, compact single-hidden-layer ELMs (with as few as 32---and in the MHD test, 8---fixed $\tanh$ features) trained by damped Gauss--Newton can achieve high accuracy within modest wall-clock budgets. Under comparable computational budgets, the full representation outperforms WENO5-Z on several benchmarks while remaining competitive on the multi-interaction five-state Burgers problem, where WENO5-Z achieves a lower mean relative $L^2$ error.

Beyond elementary Riemann configurations, the framework extends cleanly to sonic-attached compound waves---accurately tracking the coupled intermediate shock and slow rarefaction in the selected coplanar Brio--Wu MHD branch---and to evolving wave topologies. Through an event-driven controller that pairs local Riemann reconstruction for discontinuity collisions with prescribed characteristic continuation rules for continuous-front encounters, as well as Jacobian-based detection of smooth-data shock birth, the method maintains sharp wave geometry across topological transitions. A rigorous analysis of error propagation across successive interaction events remains an important direction for future theory.

Several limitations motivate further development:
\begin{itemize}
    \item More robust and efficient optimization strategies are needed to handle the tightly coupled learning of moving interface geometry and regional solution states, particularly as the number of active waves grows.
    \item Extending the framework to two-dimensional Euler vortical structures and developing automated criteria for selecting admissible MHD wave branches require additional modeling and analysis.
    \item Simultaneous multi-wave interactions involving more than two interfaces go beyond the current pairwise event processor and call for joint determination of outgoing wave configurations and consistent multi-region reconstruction.
\end{itemize}

\section{Declaration}
\begin{enumerate}
\item {\bf Conflicts of interest/Competing interests.} The authors have no known competing financial interests or personal relationships that could have appeared to influence the work reported in this manuscript.

\item {\bf Availability of data and material.} The datasets generated during and/or analysed during the current study are available from the corresponding author on reasonable request.

%\item {\bf Code availability.}  The codes during the current study are available from the corresponding author on reasonable request.

%\item {\bf Authors' contributions.} All authors contributed equally to this manuscript.
\end{enumerate}

\appendix

\section{Extreme Learning Machine and Experimental Configurations}
\label{app:elm}

The losses in Sections~3 and~4 use empirical mean-square residuals. For
$\mathbf r=(r_1,\ldots,r_d)^{\mathsf T}$ on a nonempty collocation set
$\mathcal S=\{z_n\}_{n=1}^{N}$, define
\begin{equation}
 \|\mathbf r\|_{\mathcal S}^2
 :=\frac{1}{Nd}\sum_{n=1}^{N}\sum_{a=1}^{d}|r_a(z_n)|^2,
 \qquad
 \|\mathbf r\|_{\mathcal S}:=\bigl(\|\mathbf r\|_{\mathcal S}^2\bigr)^{1/2}.
 \label{eq:discrete-residual-norm}
\end{equation}
Each term uses its own sample set and component count ($d=1$ for scalars);
the subscript $\mathcal S$ is omitted in the loss formulas. Interface samples
lie on the moving space--time interfaces; other terms use
the corresponding space--time or boundary points. For a binary activity
mask $m_n\in\{0,1\}$,
\[
 \|\mathbf r\|_{\mathcal S,m}^2
 =\frac{\sum_{n=1}^{N}m_n\sum_{a=1}^{d}|r_a(z_n)|^2}
 {d\sum_{n=1}^{N}m_n},\qquad \sum_{n=1}^{N}m_n>0.
\]
An empty active set contributes zero. Loss weights multiply these averages.

For input $\mathbf z\in\mathbb R^{d_{\rm in}}$, the single-hidden-layer ELM
of width $n$ and output dimension $d_{\rm out}$ is \cite{HuangWu2025}
\begin{equation}
  \boldsymbol\phi(\mathbf z)=\tanh(W\mathbf z+\mathbf b),
  \qquad
  NN_\theta(\mathbf z)=B\boldsymbol\phi(\mathbf z)+\mathbf d,
  \label{eq:elm-layer-map}
\end{equation}
with componentwise $\tanh$. The randomly initialized hidden parameters
$W\in\mathbb R^{n\times d_{\rm in}}$ and $\mathbf b\in\mathbb R^n$ remain
fixed; $B\in\mathbb R^{d_{\rm out}\times n}$ and
$\mathbf d\in\mathbb R^{d_{\rm out}}$ form the trainable coefficients
$\theta$. Inputs are normalized space--time, fan, or interface coordinates,
and outputs enter the representations of Section~\ref{sec:method}.
Although the readout is affine, its physical residuals are generally nonlinear.
For weighted residual vector $r(\theta)$, Jacobian $J$, and diagonal matrix
$S$ of Jacobian column norms bounded below by a positive floor, the damped
Gauss--Newton update is
\begin{equation}
  \bigl[(JS^{-1})^{\mathsf T}(JS^{-1})+\mu I\bigr]\,\mathbf v
  =-(JS^{-1})^{\mathsf T} r(\theta),
  \qquad \Delta\theta=S^{-1}\mathbf v,
  \quad \mu>0.
  \label{eq:elm-gn-step}
\end{equation}
Only the readouts of active networks are updated.

\subsection{Configurations of the numerical experiments}
\label{subsec:ablation-configurations}

Except for the sine-data bases below, regional, fan, front, and available
global ELMs use 32 fixed $\tanh$ features, reduced to eight for Brio--Wu.
Auxiliary boundary TraceNets use 32 features in one-dimensional Burgers and
eight for the Brio--Wu compound wave. The three-state and five-state
Burgers and Sod ablations have 30\,s budgets; the two-dimensional branching
and circular-rarefaction runs have 300\,s caps. The shallow-water and Euler
interaction stages use $240+60$\,s and $140+60$\,s, respectively, and
Brio--Wu uses 1200\,s. Global ELM baselines are included for three-state and
five-state Burgers, circular rarefaction, and Sod. Branching runs stop at
the damping limit. Table~\ref{tab:ablation-sampling} lists nominal sample
counts per residual sampler batch, rather than totals over regions or
interfaces, before activity masking. The Fan column specifies a separate
fan-interior batch; in three-state and five-state Burgers and Brio--Wu,
fan PDE batches instead use the PDE count. Dashes indicate no separately
specified batch. The Euler interaction entry $512/1000$ denotes pre- and
post-event PDE counts. Computations use Python 3.13.5 and PyTorch 2.8.0 with CUDA 12.9
in double precision (\texttt{float64}).

For sine-data Burgers, the smooth-stage field combines 256 fixed $\tanh$
features, 192 spatial Fourier modes, and 12 Chebyshev time functions.
Starting from 1024 PDE and 512 characteristic ODE points, 14 residual-based enrichment
rounds add 256 and 128 points per round, respectively; 119 Gauss--Newton
steps are accepted. Each restarted regional field uses a constant mode,
64 spatial sine--cosine pairs, and 12 trigonometric time functions. The
strong PDE and post-birth Rankine--Hugoniot speed residual weights are 1
and 10. Seven residual-based enrichment rounds add 256 points per region to the initial
4096, giving 5888 points after 176 accepted steps.

\begin{table}[h]
  \centering
  \caption{Nominal collocation sample counts for the numerical experiments.}
  \label{tab:ablation-sampling}
  \small
  \begin{tabularx}{\linewidth}{@{}>{\raggedright\arraybackslash}Xrrrrr@{}}
    \hline
    Benchmark & PDE & Fan & Interface & Initial & Boundary\\
    \hline
    Three-state Burgers & 256 & -- & 256 & 256 & 128\\
    Five-state Burgers & 320 & -- & 288 & 160 & 128\\
    Sine pre-stage & 1024--4608 & -- & -- & -- & --\\
    Sine restart & 4096--5888 & -- & -- & -- & --\\
    2D Burgers shock--shock interaction & 1024 & -- & 768 & 1024 & --\\
    Circular Burgers, fan modes & 384 & 384 & 256 & 768 & 256\\
    Circular Burgers, global ELM+GN baseline & 4096 & -- & -- & 2048 & 1024\\
    Shallow-water shock--shock interaction & 384 & 320 & 320 & 256 & 128\\
    Euler Sod & 512 & 384 & 384 & 320 & 160\\
    Euler shock--rarefaction interaction & 512/1000 & 384 & 384 & 320 & 128\\
    Brio--Wu MHD & 96 & -- & 128 & 128 & 128\\

    \hline
  \end{tabularx}
\end{table}

\subsection{Configurations of the additional neural baselines}
\label{subsec:external-baseline-configs}

The comparisons in Tables~\ref{tab:exp-burgers-three-state-error} and
\ref{tab:exp-sod-error} use double precision, the same GPU, and 30\,s
budgets for seeds 1234, 2345, and 3456; in-progress updates may finish
after the cap. Recorded times are 30.02--30.46\,s for Burgers and
30.04--32.42\,s for Sod. Separate 300\,s runs use seed 1234.
All L-BFGS runs below use unit initial step size and a strong Wolfe line search.

\paragraph{WFA with trainable MLPs}
The $\tanh$ MLPs have affine heads and retain the fan lifting, moving
interfaces, and physical losses. Table~\ref{tab:wfa-mlp-configs} gives
hidden-layer depth, width, and joint Adam rates. Burgers assigns trace
and rarefaction-edge networks to the regional optimizer group and divides
the budget equally among three event stages, without warm-up. Sod uses
rate $8\times10^{-4}$ during the first 10\% of its Adam phase before
switching to the joint rates. Adam clips gradients at norm 100.
The hybrid switches to L-BFGS after about 80\% of each Burgers stage or
the full Sod budget, with at most three iterations per call and fixed
collocation draws from a seeded closure for each stage or run. The
300\,s Sod WFA run restarts Adam at the joint rates from the 30\,s weights.

\begin{table}[htbp]
  \centering\small
  \caption{Trainable MLP configurations for the wave-family-aware solver.}
  \label{tab:wfa-mlp-configs}
  \setlength{\tabcolsep}{4pt}
  \begin{tabular}{@{}lcc@{}}
    \hline
    Configuration & Three-state Burgers & Euler Sod\\
    \hline
    RegionNet and fan correction (depth, width) & $(3,48)$ & $(3,64)$\\
    Shock FrontNet (depth, width) & $(3,40)$ & $(3,40)$\\
    Rarefaction FrontNet (depth, width) & $(2,24)$ & $(3,40)$\\
    Contact FrontNet (depth, width) & -- & $(3,40)$\\
    Fan endpoint TraceNet (depth, width) & $(2,24)$ & --\\
    Adam learning rate, regional group & $4\times10^{-4}$ & $3\times10^{-4}$\\
    Adam learning rate, front group & $8\times10^{-4}$ & $6\times10^{-4}$\\
    \hline
  \end{tabular}
\end{table}

\paragraph{Fixed-feature controls}
The global ELM uses 256 fixed $\tanh$ features; the fixed-partition ELM
uses four equal spatial blocks with 64 features each and locally rescaled
spatial input. A raw-state continuity penalty of weight 10 uses 128
samples per block face per Burgers draw and 160 per Sod draw. Both use
the corresponding global solver's PDE and data losses and fit affine
readouts by damped Gauss--Newton.

\paragraph{Scalar wPINN adaptation}
The solution and test MLPs have four width-20 and three width-10 sine
layers, respectively. For rescaled $z_x,z_t\in[0,1]$, the nonnegative
test function is $16z_x(1-z_x)z_t(1-z_t)$ times the squared test output.
The fully integrated smoothed Kru\v{z}kov residual uses smoothing $0.01$
and maximizes over 401 equally spaced entropy levels on $[-8,4]$.
Its squared positive violation is divided by the sample mean squared
spatial test derivative, floored at $10^{-14}$. Sampling uses a fixed
2048-point scrambled Sobol interior set, 801 uniform initial points,
and 128 uniform times per spatial boundary. The summed initial and two
boundary mean-square losses have weight 10. Each solution Adam step
at $10^{-3}$ follows six test-network Adam ascent steps at $1.5\times10^{-3}$.
The test network and optimizer reset every 10\% of the budget (about
3\,s or 30\,s).

\paragraph{WHC-PINN adaptation}
For Sod, six width-50 $\tanh$ layers predict $(\rho,u,p)$, with softplus
plus $10^{-5}$ for density and pressure. Squared conservative Euler
residual components are weighted pointwise by
$[1+0.2(|u_x|-u_x)]^{-1}$ and averaged over collocation points.
PDE, initial-data, and global conservation losses have weights 10, 10,
and 1. Conservation compares the change in the spatial mean conservative
state from $0$ to $T$ with
$T[F(U_L)-F(U_R)]/(x_{\max}-x_{\min})$ for prescribed far-field states;
no separate boundary penalty is used. Initial and conservation terms
each use 100 uniform interior spatial points. The 20000-point scrambled
Sobol pool covers $t\in[0.01,0.2]$. Adam at $10^{-3}$ draws 2048 points
with replacement per step during the first 80\% of the budget; L-BFGS
then uses the first 4096 points and at most four iterations per call.

\section{Validation of the candidate wave classifier}
\label{app:wave-probe-validation}

We assess the characteristic-projection rule of
Section~\ref{subsec:initial-identification} on the two genuinely nonlinear
families of shallow water and ideal-gas Euler. Each probe is trained in
double precision for 30\,s of wall-clock time with two CPU threads and
initialization seed 1234, on $[-2.5,2.5]\times[0,0.1]$ with the initial
jump at $x=0$. Concurrent probes use disjoint CPU-core pairs.
The coarse state network takes the learned inverse characteristic
coordinates as additional inputs. Training combines the PDE and
initial and far-field penalties with the forward characteristic ODE,
inverse transport, and cycle consistency losses. The state network has
three width-48 hidden layers and the forward and inverse maps each have
two width-32 hidden layers.

We compute $S_k$ and $C_k$ by trapezoidal quadrature on 5001 uniform
spatial points, using $\varepsilon_C=10^{-14}$ in the experiment's units.
The thresholds $\tau_S=0.01$ and $\tau_C=0.15$ are fixed for all runs.
A family receives a shock or rarefaction label if
\eqref{eq:probe-candidate-label} returns that label at each of
$t/T_p=0.6,0.8,1$. All other outcomes are unresolved.
The exact Riemann star depth or pressure enters only the reference
classification, after the candidates are recorded. For a reference
star value $q^*$ and exterior value $q_K$ ($q=h$ or $p$), the reference
class is zero or below tolerance when
$|q^*-q_K|\le 10^{-6}+10^{-3}\max\{|q^*|,|q_K|\}$.
Outside this tolerance, the sign of $q^*-q_K$ gives the shock or
rarefaction label as described in Section~\ref{subsec:initial-identification}.

\begin{table}[htbp]
  \centering\small
  \caption{Agreement of candidate outer-wave pairs with exact Riemann classifications.}
  \label{tab:wave-probe-validation}
  \setlength{\tabcolsep}{4pt}
  \begin{tabular}{@{}lrrrr@{}}
    \hline
    Cases & Total & Both correct & Unresolved & Resolved incorrectly\\
    \hline
    Euler canonical problems & 4 & 4 & 0 & 0\\
    Shallow-water canonical problems & 4 & 4 & 0 & 0\\
    Euler interaction, right initial jump & 1 & 1 & 0 & 0\\
    Randomly sampled Euler problems & 50 & 42 & 7 & 1\\
    \quad Small reference margin & 10 & 3 & 6 & 1\\
    \quad Larger reference margin & 40 & 39 & 1 & 0\\
    Zero or below-tolerance outer waves & 4 & 0 & 4 & 0\\
    \hline
  \end{tabular}
\end{table}

Table~\ref{tab:wave-probe-validation} counts a pair as correct only
when both outer-family labels match the Riemann reference. A pair is
unresolved if either candidate is unresolved. In each canonical group,
the four cases cover the four shock and rarefaction combinations.
The random Euler group contains 50 independently sampled initial state
pairs. The density and pressure states were drawn
independently from log-uniform distributions on $[0.2,2]$ and $[0.1,2]$,
respectively. The mean and jump of the initial velocities were drawn
uniformly on $[-1.5,1.5]$. The two indented rows partition these
50 cases using the diagnostic margin
\[
 \frac{\min\{|p^*-p_L|,|p^*-p_R|\}}{\max\{p^*,p_L,p_R\}}\le 0.05
\]
for the small-margin group. This group accounts for 6 of the
7 unresolved pairs and the single resolved error, in which a
left shock was classified as a rarefaction.

In the uniform shallow-water, stationary Euler contact, and two
weak-jump cases, all eight outer-family candidates were unresolved.
The reference assigns both outer waves to the zero or below-tolerance
class in these four cases. The probe therefore provides a way to defer
a topology decision when the scores do not support a wave label.
The validation concerns outer-family candidates for a single
initialization seed and does not assess contact identification or
admissibility of a subsequently trained interface solution.

\bibliographystyle{elsarticle-num}
{\footnotesize
\bibliography{references}
}

\end{document}